\documentclass[12pt,reqno]{amsart}
\usepackage[T1]{fontenc}
\usepackage{lmodern,amsmath,amssymb,enumerate,booktabs,array}
\usepackage{url}
\usepackage[hidelinks,bookmarksnumbered]{hyperref}

\allowdisplaybreaks[2]
\newcommand{\ind}{\mathbf 1}
\newcommand{\EE}{\mathbb E}
\newcommand{\sfD}{\mathcal D}
\newcommand{\fN}{\mathcal F_N}
\newtheorem{theorem}{Theorem}
\newtheorem{corollary}[theorem]{Corollary}
\newtheorem{lemma}[theorem]{Lemma}
\newtheorem{proposition}[theorem]{Proposition}
\numberwithin{equation}{section}
\numberwithin{theorem}{section}

\newcommand{\Q}{\mathbb Q}
\newcommand{\Z}{\mathbb Z}
\newcommand{\C}{\mathbb C}
\newcommand{\F}{\mathbb F_2}
\newcommand{\tr}{\operatorname{tr}}
\newcommand{\diag}{\operatorname{diag}}
\newcommand{\sym}[2]{\left(\frac{#1}{#2}\right)}
\newcommand{\va}{\boldsymbol a}
\newcommand{\SL}{\mathrm{SL}_2}
\makeatletter
\@ifundefined{subjclassname@2020}{%
  \@namedef{subjclassname@2020}{2020 Mathematics Subject Classification}}{}
\makeatother

\newcommand{\GG}{\mathbf G}
\newcommand{\wt}{\operatorname{wt}}
\newcommand{\rk}{\operatorname{rank}}
\newcommand{\adj}{\operatorname{adj}}
\newcommand{\tp}{\mathsf t}
\begin{document}
 
\title[Eta powers and quadratic twists]
 {Lacunarity of eta powers and simultaneous\\ nonvanishing of quadratic twists}
\author{Liuquan Wang}
\address{School of Mathematics and Statistics,
Wuhan University, Wuhan 430072, Hubei, People's Republic of China.}
\email{wanglq@whu.edu.cn;mathlqwang@163.com}

\date{December 15, 2026}

\begin{abstract}
Serre classified the lacunary even powers of Dedekind's eta
function. We prove his conjecture that no odd power above the
third is lacunary. Write $a_d(n)$ for the coefficient of $q^n$ in
$\prod_{m\ge1}(1-q^m)^d$. For every odd $d\ge5$, the set of
indices $n$ with $a_d(n)\ne0$ has lower density at least
$27\kappa/(8\pi^2(d-1)^2)$, where $\kappa=\prod_{j\ge1}(1-2^{-j})$.
The bound holds uniformly for nonzero cusp forms of weight $d/2$
with the multiplier of $\eta^d$ on the full modular group.
At each of levels two and six we partition the normalized newforms
of trivial character, taken over all even weights at least four,
into finitely many families. In each family the twists of all members
have nonzero central values on a common set of fundamental discriminants
of positive lower density, counted by absolute value. We describe three infinite families
explicitly at level two.
\end{abstract}
\maketitle

\section{Introduction}

Let $q=e^{2\pi iz}$ with $\operatorname{Im}z>0$. For each integer $d\ge1$, define $a_d(n)$ by
\begin{equation}\label{eq:prod}
  \sum_{n\geq0}a_d(n)q^n=(q;q)_\infty^d
  :=\prod_{m\geq1}(1-q^m)^d,\qquad |q|<1.
\end{equation}
Thus $a_d(n)$ is the coefficient of $q^{n+d/24}$ in $\eta(z)^d$,
where $\eta(z)=q^{1/24}(q;q)_\infty$ is Dedekind's eta function.
We write
\[
  N_d(X)=\#\{0\le n<X:a_d(n)\ne0\}.
\]
We say that $\eta^d$ is \emph{lacunary} if $N_d(X)=o(X)$.

The first and third powers are lacunary. Indeed, Euler's pentagonal
number theorem and Jacobi's identity \cite[p.~203]{Serre} give
\begin{align}
(q;q)_\infty&=\sum_{n=-\infty}^\infty (-1)^nq^{n(3n-1)/2}, \\
(q;q)_\infty^3&=\sum_{n=0}^\infty (-1)^n(2n+1)q^{n(n+1)/2}.
\end{align}
Hence $N_1(X)\asymp N_3(X)\asymp\sqrt X$.
Serre \cite[Th\'eor\`emes~1 and~2(iv)]{Serre} classified the even
powers. The lacunary ones are precisely those with
$d=2,4,6,8,10,14,26$. For all other positive even $d$ he proved
$N_d(X)\gg_d X$.

For odd $d\ge5$, Serre \cite[\S3.2(b), p.~217]{Serre} conjectured
that $\eta^d$ is nonlacunary and suggested the stronger asymptotic
$N_d(X)\sim X$. We prove the first assertion by showing that the
nonzero coefficients have positive lower density, with an explicit
bound. Our argument leaves the density-one question open.

Write $\kappa=\prod_{j\ge1}(1-2^{-j})=0.288788\ldots$ for the
limiting probability that a square matrix with independent uniform
entries in $\F$ is invertible.

\begin{theorem}\label{main}
For every odd integer \(d\ge5\), we have
\begin{equation}\label{eq:main}
 \liminf_{X\to\infty}\frac{N_d(X)}{X}
 \ \ge\ \frac{27\kappa}{8\pi^2(d-1)^2}
 \ >\ \frac{27}{28\pi^2(d-1)^2}.
\end{equation}
\end{theorem}

This completes the classification of lacunary powers of $\eta$.

\begin{corollary}\label{classification}
For every positive integer \(d\), we have
\[
  \liminf_{X\to\infty}\frac{N_d(X)}{X}>0
  \quad\Longleftrightarrow\quad
  d\notin\{1,2,3,4,6,8,10,14,26\}.
\]
For each of the nine exceptional exponents, \(N_d(X)=o(X)\).
\end{corollary}

The two odd exceptions in Corollary~\ref{classification} share a
stronger property. By the identities of Euler and Jacobi, the
support of each series lies in the value set of a single quadratic
polynomial.
More generally, a series is \emph{superlacunary} if its support lies
in a finite union of such sets. Ono and Robins
\cite[pp.~1023--1024]{OR} proved that among the positive integral
powers of $\eta$ only $\eta$ and $\eta^3$ are superlacunary.
Gordon asked whether every lacunary modular form of half-integral weight is
superlacunary. As Cooper, Gun and Ramakrishnan
\cite[pp.~659--660]{CGR} observed, a positive answer would therefore
imply Serre's nonlacunarity conjecture.

Since a quadratic polynomial takes only $O(\sqrt X)$ distinct
values in $[0,X)$ on integer arguments, superlacunarity of
$\eta^d$ would imply $N_d(X)\ll_d\sqrt X$.
For odd $d\ge5$, Ono \cite[Corollary~2]{Ono}
used the Fundamental Lemma of Ono and Skinner \cite{OS} to prove
$N_d(X)\gg_d X/\log X$.
Balog and Ono \cite[Theorem~3]{BO} extended this to short intervals,
obtaining $N_d(X+H)-N_d(X)\gg_d H/\log X$ for
$X^{1-\delta_d}\le H\le X$ with some $\delta_d>0$.

Fix an odd $d\ge5$ and put $h=(24,d)$ and $v=24/h$. The coefficient
$a_d(n)$ occurs in $\eta(vz)^d$ at the integral exponent
$t_n=(24n+d)/h$. List in increasing order the indices $n<X$ for
which $t_n$ is squarefree and $a_d(n)\ne0$. By Das and Sarkar
\cite[Theorem~1.2]{DS}, the coefficients at consecutive indices
in this list change sign $\gg_{d,\epsilon}X^{1-\epsilon}$ times
for every $\epsilon>0$. Their theorem applies since
$\eta(vz)^d$ has weight at least $5/2$, level $v^2$ and initial
exponent $d/h$ coprime to $2v$.

For nonvanishing alone, Ono's bound persists even when $t_n$
is squarefree with at most two prime factors. To see this, let
$\ell>3$ be prime and choose $0\le n_\ell<\ell$ with
$\ell\mid t_{n_\ell}$. Charlton, Mauth and Medvedovsky
\cite[Theorems~A and~C]{CMM} proved that $a_d(n_\ell)$ is odd
for a positive proportion of primes $\ell$. For $\ell>\max\{24,d\}$,
$t_{n_\ell}=\mu\ell$ with $1\le\mu<v$ and $(\mu,v)=1$.
Since $v=8$ or $24$, $\mu$ is $1$ or a prime smaller than $\ell$.
Thus $t_{n_\ell}$ determines $\ell$ as its largest prime factor,
and taking $\ell\le X$ gives $\gg_d X/\log X$ distinct indices below $X$.

Counting all odd coefficients can yield a larger lower bound.
For instance, $\eta(8z)^{21}\equiv\Delta(z)^7\pmod2$,
where $\Delta=\eta^{24}$. By Nicolas and Serre \cite[Th\'eor\`eme~5.1]{NS},
$\Delta^7$ has Hecke nilpotence order three modulo two. Since the
exponents are $8n+7$, the asymptotic formula of Bella\"iche and
Nicolas \cite[Th\'eor\`eme~3]{BN} gives
\[
 \#\{0\le n<X:a_{21}(n)\ \text{is odd}\}
       \sim C\,\frac{X\log\log X}{\log X}
 \qquad(C>0).
\]

The odd coefficients nevertheless have density zero for every $d$.
Serre \cite[\S3.4, p.~219]{Serre} deduced this from his
divisibility theorem for even powers via the congruence
$a_d(n)\equiv a_{2d}(2n)\pmod2$. Thus the lower bound in
Theorem~\ref{main} still holds if we count only the
\emph{nonzero even} coefficients.

The nonvanishing estimate extends to forms with complex coefficients.
In fact, Theorem~\ref{main} holds uniformly over all nonzero cusp
forms on $\SL(\Z)$ with the same weight and multiplier as $\eta^d$.

Let $j(z)=q^{-1}+744+196884q+\cdots$ be the modular invariant.
For a nonzero polynomial $P\in\C[x]$ of degree $m$, write
\begin{align}
 \eta(z)^d P(j(z))=q^{d/24-m}\sum_{n\ge0}a_{d,P}(n)q^n, \\
 N_{d,P}(X):=\#\{0\le n<X:a_{d,P}(n)\ne0\}.
\end{align}
The form $\eta^dP(j)$ is cuspidal precisely when $24m<d$.
Every nonzero cusp form on $\SL(\Z)$ with the same weight and
multiplier as $\eta^d$ arises this way. Indeed, its quotient by
$\eta^d$ is holomorphic on the upper half-plane and meromorphic
at the cusp. Since $j$ has a simple pole there, we can cancel
the principal part by subtracting a polynomial in $j$. The remaining
modular function is holomorphic everywhere, hence constant
\cite[Ch.~VII, proof of Proposition~6]{SerreCourse}.

\begin{theorem}\label{whole}
For each odd $d\ge5$,
\begin{equation}\label{uniform}
 \liminf_{X\to\infty}\ \inf_{\substack{0\ne P\in\C[x]\\24\deg P<d}}
 \frac{N_{d,P}(X)}X\ \ge\
 \frac{\kappa}{\pi^2(d-1)^2}
 \begin{cases}27/8 & 3\nmid d,\\ 64 &3\mid d.\end{cases}
\end{equation}
\end{theorem}

The infimum in \eqref{uniform} allows $P$ to vary with $X$.
In particular, $N_{d,P}(X)\ge 27X/(28\pi^2(d-1)^2)$ once $X$
exceeds a threshold depending only on $d$. Here $\kappa>2/7$
follows by retaining the first five factors and bounding the
remaining product below by $1-\sum_{j>5}2^{-j}$.

The smallest odd $d$ for which $P$ can be nonconstant is $25$.
In this case
\[
 \eta^{25}(j-\alpha)=q^{1/24}\big(1+(719-\alpha)q+O(q^2)\big).
\]
Taking $\alpha=719$ cancels the term at $q^{25/24}$, the leading
term of $\eta^{25}$ itself. After replacing $z$ by $24z$, the
first nonzero terms of $\eta^{25}(j-719)$ and $\eta^{25}$ occur
at indices $1$ and $25$, respectively. Both indices have the same
squarefree part.

This suggests grouping the coefficients of a form with integral
exponents by the squarefree part $D$ of the index. We call the
square class $D$ \emph{occupied} if the coefficient at $Du^2$ is
nonzero for some $u\ge1$. In the example both forms occupy the
class $D=1$, although the coefficient of $q$ in $\eta(24z)^{25}$
vanishes.

A whole class can also vanish. For instance, Newman's zero
$a_{15}(53)=0$ \cite{Newman} occurs at the exponent
$8\cdot53+5=429$ of $\eta(8z)^{15}$. Heim, Neuhauser and Rupp
\cite[Corollary~5.3]{HNR} showed that $a_{15}(n)=0$ whenever
$8n+5=429(2j+1)^2$ with $j\ge0$. As Pribitkin
\cite[Remark~(iii)(a) following Theorem~3]{Prib} noted, each
of $\eta^5$, $\eta^7$ and $\eta^{15}$ has infinitely many zero
coefficients. Extending Serre's tables, Heim, Neuhauser and Weisse
\cite[\S2]{HNW} exhibited $\gg\sqrt X$ zeros with $n<X$ in
each case.

Serre \cite[\S3.2(b)]{Serre} suggested studying such zeros
through the work of Shimura \cite{Shim73} and Waldspurger
\cite{Wald}. For the Hecke eigenforms considered here, a single
coefficient suffices to decide whether a class is occupied.
Indeed, the recurrence for $T_{p^2}$ propagates vanishing at $D$
to every index $Du^2$. The Shimura
correspondence for the eta multiplier \cite{AADPublished,Yang}
associates to each such eigenform a newform of level two or six.
Waldspurger's theorem then relates the coefficient at $D$ to
the central value of a quadratic twist of this newform.

The weight and the Atkin--Lehner signs of the newform determine
which twists occur. To treat all sign patterns at a given weight,
we allow the eta multiplier to vary (Section~\ref{series}).
Let $\fN$ be the set of normalized
holomorphic newforms of level $N$, trivial character and even
weight $2k\ge4$. For $f\in\fN$ let $w_p(f)$ be its Atkin--Lehner
sign at $p\mid N$. We normalize $L(f,s)$ to have center $k$ and
write $\chi_a$ for the primitive quadratic character of the square
class of $a$, with $\chi_1=1$. We use $(a/c)$ or $\sym ac$ for
the Kronecker symbol.

For $N=2,6$ define $\epsilon=\epsilon_f$ and $b_f$ by
\begin{equation}\label{residue}
 \epsilon=
 \begin{cases}(-1)^k&N=6,\\(-1)^{k+1}&N=2,\end{cases}
 \quad b_f\equiv\epsilon\pmod4,\quad
 \sym{p}{b_f}=-w_p(f)\quad(p\mid N).
\end{equation}
These conditions determine a unique reduced class $b_f\bmod 4N$.
Once $b_f\bmod4$ is fixed, $(2/b_f)$ determines $b_f\bmod8$.
For $N=6$, quadratic reciprocity then determines $b_f\bmod3$
from $(3/b_f)$. We write
\[
 \sfD_N(b)=\{D>1:D\text{ squarefree},\ D\equiv b\pmod{4N}\}.
\]
For $D\in\sfD_N(b_f)$ the integer $\epsilon D$ is a fundamental
discriminant prime to $N$.

For multiplier exponents coprime to six, Williams
\cite[Theorem~1.1]{Williams} gives an explicit Kohnen--Zagier
formula. For our purposes it suffices to know when the central
value vanishes. In Section~\ref{twists} we show that for each
$f\in\fN$ at either level there is a corresponding eigenform $G$
of half-integral weight, rescaled to have integral exponents, such that
\[
 [q^D]G\ne0\quad\Longleftrightarrow\quad
 L(f\otimes\chi_{\epsilon_f D},k)\ne0
 \qquad(D\in\sfD_N(b_f)).
\]
Thus the occupied classes of $G$ in $\sfD_N(b_f)$ count precisely
the nonvanishing twists of $f$ in this family.

\begin{theorem}\label{twmain}
For $N=2,6$, as $Y\to\infty$, uniformly in all $f\in\fN$,
with $2k$ denoting the weight of $f$,
\begin{equation}\label{valcount}
 \#\{D\in\sfD_N(b_f):D<Y,\ L(f\otimes\chi_{\epsilon_f D},k)\ne0\}
 \ \ge\ (\rho_N-o(1))Y ,
\end{equation}
where
\[
                   \rho_6=\frac{9\kappa}{1024\pi^2},
        \qquad     \rho_2=\frac{\kappa}{8\pi^2}.
\]
\end{theorem}

For newforms of general level, Ono and Skinner \cite[Corollary~3]{OS}
obtained a lower bound of order $Y/\log Y$ for the number of
nonvanishing quadratic twists under suitable local conditions.
For Ramanujan's $\Delta$, Kohnen \cite{Kohnen} proved that a positive
proportion of positive fundamental discriminants give twists with nonzero
central value. For each prime
$p\equiv1\bmod4$ and each weight in $\{12,16,20\}$, Makiyama
\cite[Theorem~2.1]{Makiyama} showed that a positive proportion of
positive fundamental discriminants give a nonzero central twist for
at least one newform of that weight and level $p$.
At levels two and six, Theorem~\ref{twmain} gives a lower bound
uniform in the individual newform and its weight. By the squarefree sieve, $\sfD_6(b_f)$ and $\sfD_2(b_f)$ have
densities $3/(8\pi^2)$ and $1/\pi^2$. Thus within the prescribed
classes the lower proportions are at least $3\kappa/128$ and
$\kappa/8$, respectively.

Theorem~\ref{twmain} allows even the weight of $f$ to vary with
$Y$. The discriminants for which the central value is nonzero
may still depend on $f$. To obtain simultaneous nonvanishing,
we partition the newforms into finitely many families. Within
each family we can take a common set of discriminants of positive
lower density. For a set $E$ of positive integers, write
\[
 \underline\delta(E)=\liminf_{Y\to\infty}Y^{-1}\#\{D\in E:D<Y\}.
\]

\begin{theorem}\label{simul}
For $N=2,6$ one can partition $\fN$ into finitely many families
$\mathcal H$ with the following property. The class $b_f=b$ and
the sign $\epsilon_f=\epsilon$ are constant on $\mathcal H$,
and there is a set $E_{\mathcal H}\subseteq\sfD_N(b)$ such that
$\underline\delta(E_{\mathcal H})\ge\rho_N$ and
\[
 L(f\otimes\chi_{\epsilon D},k)\ne0
 \qquad(D\in E_{\mathcal H},\ f\in\mathcal H,\ \mathrm{wt}(f)=2k).
\]
At level two, for each $b=3,5,7$ one can take as a single family
all $f$ with $b_f=b$. The common set $E_{\mathcal H}$ can be chosen to
contain every positive $D$ in the corresponding row, where $p,q$ are primes.
\[
\begin{array}{c|c|c|l}
 b&D&\epsilon D&\text{conditions modulo eight}\\ \hline
 3&p&-p&p\equiv3\\
 5&p&p&p\equiv5\\
 7&pq&-pq&p\equiv3,\ q\equiv5
\end{array}
\]
For $b=1$ at level two, at most three families suffice.
\end{theorem}

For instance, every $f\in\mathcal F_2$ of weight divisible by
four with $w_2(f)=+1$ has $b_f=3$. The first row gives a nonzero
central twist by $\chi_{-3}$ for all these forms simultaneously.

This family includes the weight-eight form of level two studied
by Chida and Wakatsuki \cite[Theorems~1.2--1.3]{CW}. For this
form and the weight-four newform of level six they proved
nonvanishing for every twist by a negative prime discriminant
with root number $+1$. For the weight-four form of level six,
Theorem~\ref{twmain} concerns positive discriminants
$D\equiv5\bmod24$. Ochiai, Wakatsuki and Yokoyama
\cite[\S5]{OWY} give further examples in higher weights at level two.

Theorems~\ref{whole} and~\ref{twmain} both rest on a uniform
lower bound for the number of occupied square classes $D<Y$
(Proposition~\ref{liftcount}).
For an eigenform $G$ attached to $f$, each such class with $D>1$
gives a nonvanishing twist of $f$. For a general cusp form we must
also locate the first nonzero coefficient in each occupied class.
As we show in Section~\ref{series}, the least $u$ for which the
coefficient at $Du^2$ is nonzero equals the order at infinity of
the Shimura lift of index $D$. Its Atkin--Lehner signs force equal
orders at all cusps, so the valence formula gives $u\le(d-1)/4$.
Thus each occupied $D<16Y/(d-1)^2$ contributes a distinct nonzero
term below $Y$, explaining the factor $(d-1)^{-2}$ in
Theorem~\ref{whole}.

To count occupied classes, we first pass to an integral form
without creating any new ones. As the example of $\eta^{25}$
shows, the coefficient at $D$ alone can miss an occupied class.
In Section~\ref{arith} we therefore choose a column of forms in the
Hecke span of the integral form so that the coefficient vector
$\va(D)$ is nonzero precisely when $D$ is occupied for that form.
A Hecke congruence modulo eight allows us to
divide out one factor of two for each prime dividing $D$.
We then remove the largest power $2^\mu$ of two common to all
the resulting entries and choose a coordinate $i$ that is odd
for at least one $D$. This gives the test
\[
 A(D):=2^{-\mu-\omega(D)}\va_i(D)\pmod2,\qquad
 A(D)=1\ \Longrightarrow\ D\text{ is occupied}.
\]
Here $D>1$ is squarefree and prime to $N$, and $\omega(D)$ counts
its prime factors.

The parity $A(D)$ depends only on a labelled graph. Its vertices
are the prime factors of $D$, labelled by their residues modulo
$8$ or $24$, and its arrows record their mutual quadratic residue
symbols.
We adapt the contraction argument of OpenAI
\cite[Proposition~7.9(2), (7.16)]{OAI} and Burungale and Tian
\cite[\S7.4 and Theorem~8.4]{BT} to the eta multiplier.
Changing the signs of both residue symbols for a pair of primes
changes $A$ by its value on the graph obtained by merging the pair.
We also prove two vanishing rules. The first concerns a vertex
of mark zero with no outgoing arrows. The second concerns
repeated labels in an ordered graph. It is the key to showing
that the three rules determine $A$ from its values on graphs
of at most six vertices.
We state the three rules in Section~\ref{series} and prove them
in Section~\ref{graphproof} using the results of Section~\ref{arith}
and Appendices~\ref{period} and~\ref{trace}.

The difficulty is to obtain a positive proportion of graphs with
$A=1$ as the number of vertices grows. In Section~\ref{basic}
we separate each label into a sign, determined modulo four, and
a mark recording the remaining bits. For fixed signs and arrows,
$A$ is a polynomial of bounded degree in the marks. Consequently,
if one choice of marks gives $A=1$, a positive proportion do.
We seek such a choice supported on at most six vertices. Leaving
their signs free, we use the merging rule to express a leading
coefficient in these signs as a determinant over $\F$. Its
probability of being nonzero stays bounded away from zero as
the matrix grows. Since at most six signs remain free, this gives
a positive proportion of graphs with $A=1$. The resulting bound
\eqref{early}, together with Proposition~\ref{graph} and the transfer
to squarefree integers in Lemma~\ref{transfer}, already proves
the classification in Corollary~\ref{classification}. The sharper
counts for arrows and marks in Sections~\ref{edges} and~\ref{marks}
give the constants in Theorems~\ref{whole} and~\ref{twmain}.

Since the values on graphs of at most six vertices determine $A$,
only finitely many tests occur at each level as the weight varies.
In Section~\ref{twists} we group newforms by their chosen test $A$.
Each $D$ with $A(D)=1$ then gives a nonvanishing twist for the
entire family, proving Theorem~\ref{simul}.

\section{Square classes and quadratic residue symbols}\label{series}

To obtain all the Atkin--Lehner sign patterns in Theorem~\ref{twmain},
we fix the weight \(d/2=k+1/2\), with \(k\ge2\), and allow the
multiplier to vary. Its exponent \(r\) satisfies
\(1\leq r<24\) and \(r\equiv d\bmod4\). We use the parameters
\[
 h=(r,24),\qquad v=24/h,\qquad b=r/h,\qquad N=6/h .
\]
Write \(M_j(1)\) for the space of modular forms of weight \(j\)
on \(\SL(\Z)\), with \(M_j(1)=0\) for \(j<0\).
We shall work in the space
\begin{equation}\label{eq:space}
  V=V_{d,r}:=\{\eta(vz)^r H(vz): H\in M_{(d-r)/2}(1)\}.
\end{equation}
Before rescaling, this is precisely the space of cusp forms of
weight \(d/2\) with multiplier \(\nu_\eta^r\), where \(\nu_\eta\)
is the multiplier of \(\eta\). Indeed the least possible positive
exponent at infinity is \(r/24\), so division by \(\eta^r\)
gives a holomorphic modular form. Every series in \(V\) is
supported on the positive integers congruent to \(b\bmod v\),
which are relatively prime to \(N\). We write \(G[n]=[q^n]G\),
with the value zero for a nonintegral index.

For the forms in Theorem~\ref{whole} we take \(r\equiv d\bmod24\).
Since \(\Delta=\eta^{24}\) and \(m=\deg P\) satisfies \(24m<d\),
the factor \(\Delta^{(d-r)/24}\) cancels any pole of \(P(j)\) at
infinity. Thus \(H=\Delta^{(d-r)/24}P(j)\) belongs to
\(M_{(d-r)/2}(1)\), and the rescaled series in \(V\) is
\begin{equation}\label{eq:shifted}
 F(z)=\eta(vz)^dP(j(vz))
     =\sum_{n\geq0}a_{d,P}(n)q^{vn+c},\qquad c=d/h-vm>0.
\end{equation}
For \(d<24\) this choice gives \(r=d\), so \(H\) is constant.

\subsection{The Hecke operators}
We use the Hecke action on \(V\) to relate coefficients in the
same square class. The formulas below specialize the results of
Ahlgren, Andersen and Dicks
\cite[Theorems~1.1--1.2, Lemma~3.3 and (3.16)--(3.17)]{AADPublished}
to forms of level one before rescaling. The level and characters
after rescaling are given in the table.
\[
\begin{array}{c|rrr|cc}
 h&v&N&\text{level of }V&\psi&\xi\\ \hline
 1&24&6&576&\chi_{12}&\chi_{12}\\
 3&8&2&64&1&\chi_{-4}
\end{array}
\]
Here \(\psi\) is the character relative to the theta multiplier,
and \(\xi\) occurs in the Shimura lift. In the notation of
\cite{AADPublished}, the weight parameter is \(\lambda=k\), and
the extra power of \(\chi_{-4}\) in the theta character is
\(k+(r-1)/2\equiv0\pmod 2\).

For primes \(p\nmid N\) the commuting operators \(T_{p^2}\) preserve \(V\), with
\begin{align}
 (T_{p^2}G)[n]&=G[p^2n]+t_p(n)G[n]+P_pG[n/p^2],\label{hecke}\\
 t_p(n)&=\psi(p)\sym{(-1)^k n}{p}p^{k-1},\qquad P_p=p^{2k-1}.\nonumber
\end{align}
For each squarefree \(D\) prime to \(N\) there is a lift
\(S_D:V\to S_{2k}(\Gamma_0(N))\), with trivial character. We have
\begin{equation}\label{lift}
\begin{aligned}
 S_D(G)[m]&=\sum_{a\mid m}\sym{a}{D}a^{k-1}\xi(m/a)\,
              G[D(m/a)^2],\\
 S_D(T_{p^2}G)&=\xi(p)T_p S_D(G).
\end{aligned}
\end{equation}
Here \(S_D(G)\) is the lift of \(G(z/v)\) in \cite{AADPublished},
and the Hecke identities also hold at \(p=3\) when \(N=2\).
By \cite[(1.1), Theorems~1.1--1.2]{AADPublished} the lifts are
new at every \(p\mid N\), with Atkin--Lehner signs
\begin{equation}\label{signsAL}
        w_p=-\sym{p}{b}\qquad(p\mid N).
\end{equation}
Here the symbol at two simplifies by $(8/b)=(2/b)$. For $N=6$
we also have $b=r$, so $(12/r)=(3/b)$.

The first formula in \eqref{lift} gives \(S_D(G)[1]=G[D]\).
More generally, the lift detects the entire square class in the sense that
\begin{equation}\label{eq:class}
       S_D(G)=0\quad\Longleftrightarrow\quad
       G[Du^2]=0\quad\text{for every }u\ge1.
\end{equation}
Indeed, for \((u,N)=1\) the coefficient \(S_D(G)[u]\) is
\(\xi(u)G[Du^2]\) plus a sum involving only \(G[Dt^2]\) with
\(t\) a proper divisor of \(u\). Since \(\xi(u)=\pm1\), we can
recover these coefficients successively. For \((u,N)>1\) we already
have \(G[Du^2]=0\) by the support of \(V\). Conversely, if every
coefficient in the class vanishes, so does the divisor sum in
\eqref{lift} for every index.

Every positive index has a unique squarefree part, so the lifts
together determine \(G\). Moreover, \(u^2\equiv1\bmod v\) for
\((u,N)=1\), so only \(D\equiv b\bmod v\) can give a nonzero lift.

\subsection{Counting occupied classes}
By \eqref{eq:class}, a class $D$ is occupied for $F$ exactly when
$S_D(F)\ne0$. We shall count these classes with $D>1$. The omission
of one class has no effect on the density, and it will allow the
normalization in Section~\ref{graphproof}.

\begin{proposition}\label{liftcount}
For $N=2,6$, uniformly over all admissible pairs $(d,r)$ giving this
$N$ and all $0\ne F\in V_{d,r}$, we have
\begin{equation}\label{eq:liftcount}
 \#\{D\in\sfD_N(b):D<Y,\ S_D(F)\ne0\}
                 \ge(\rho_N-o(1))Y\qquad(Y\to\infty),
\end{equation}
where $\rho_N$ is as in Theorem~\ref{twmain}.
\end{proposition}

To prove Proposition~\ref{liftcount} it suffices to treat integral
series. Indeed, \(V\) has a basis of such series, since
\(M_{(d-r)/2}(1)\) is spanned by monomials in the normalized
Eisenstein series \(E_4,E_6\), both of which have integral
coefficients \cite[Ch.~2]{Stein}. Given \(0\ne F\in V\), choose a
\(\Q\)-linear map from the rational span of its coordinates in
this basis to \(\Q\) sending one nonzero coordinate to \(1\).
Applying the map to all the coordinates and clearing denominators
gives a nonzero integral series \(F_0\in V\). Each Fourier
coefficient of \(F\), and hence each coefficient of \(S_D(F)\)
by \eqref{lift}, is a rational linear combination of the coordinates.
The map therefore preserves every vanishing relation of this kind.
Equivalently,
\begin{equation}\label{eq:project}
 F_0[n]\ne0\ \Longrightarrow\ F[n]\ne0,\qquad
 S_D(F_0)\ne0\ \Longrightarrow\ S_D(F)\ne0.
\end{equation}
Thus any lower bound for the number of nonzero coefficients or
lifts of \(F_0\) carries over to \(F\). This reduction does not
require \(F_0\) to inherit any Hecke eigenvalue relations of \(F\).

\begin{proof}[Proof of Theorems~\ref{main} and~\ref{whole} assuming Proposition~\ref{liftcount}]
We return to the series in \eqref{eq:shifted}, with
$r\equiv d\bmod24$ and $h=(d,24)$.
For each occupied class $D$, let $u$ be the least positive integer
with $F[Du^2]\ne0$. Then $(u,N)=1$, and the lift in \eqref{lift}
starts with $\xi(u)F[Du^2]q^u$.
The Atkin--Lehner involutions act transitively on the
$2^{\omega(N)}$ cusps because $N$ is squarefree
\cite[\S2, Proposition~2]{Ogg}. Since the lift is an eigenvector
of each involution, it has order $u$ in the local parameter at
every cusp. The cusps therefore contribute $2^{\omega(N)}u$ to
the total order of vanishing. The valence formula
\cite[p.~1205]{AMR} gives
\[
 u\le M:=\frac{(d-1)[\SL(\Z):\Gamma_0(N)]}{12\cdot2^{\omega(N)}}
   =\begin{cases}(d-1)/4&N=6,\\ (d-1)/8&N=2.\end{cases}
\]
Let $M_*$ be the largest integer at most $M$ coprime to $N$.
Since $u\le M_*$, each occupied $D<vX/M_*^2$ gives a nonzero
coefficient at $vn+c=Du^2<vX$, so $n<X$. Distinct squarefree
parts give distinct $n$. Proposition~\ref{liftcount} therefore gives
\begin{equation}\label{master}
 \frac{N_{d,P}(X)}X\ge\frac{v\rho_N}{M_*^2}-o(1)
                  \ge\frac{v\rho_N}{M^2}-o(1).
\end{equation}
Substituting the values of $v$, $\rho_N$ and $M$ gives
\eqref{uniform} uniformly in $P$. The numerical factors are
$24\cdot4^2\cdot9/1024=27/8$ for $N=6$ and
$8\cdot8^2/8=64$ for $N=2$. Theorem~\ref{main} follows by taking $P=1$.
\end{proof}

\begin{corollary}\label{squarefree}
If $0\ne G\in V_{d,r}$ is a simultaneous eigenform of the $T_{p^2}$
for $p\nmid N$, then
\[
     \#\{D\in\sfD_N(b):D<Y,\ G[D]\ne0\}
                    \ge(\rho_N-o(1))Y
\]
with the same uniformity as in Proposition~\ref{liftcount}.
\end{corollary}
\begin{proof}
Suppose $G[D]=0$. We show by induction on $u$ that $G[Du^2]=0$.
This holds by the support condition if $(u,N)>1$. Otherwise, for
$u>1$ choose a prime $p\mid u$ and evaluate \eqref{hecke} at
$n=D(u/p)^2$. Since $G$ is an eigenform, this expresses $G[Du^2]$
in terms of $G[n]$ and $G[n/p^2]$. The first vanishes by induction.
The second does as well if $p^2\mid u$, and its index is nonintegral
otherwise since $D$ is squarefree. Thus \eqref{eq:class} gives
$S_D(G)\ne0$ exactly when $G[D]\ne0$, and the claim follows from
Proposition~\ref{liftcount}.
\end{proof}

For odd $5\le d<24$ the space $V_{d,d}$ is one-dimensional, so
$\eta(vz)^d$ is a simultaneous eigenform. Taking $Y=vX$ in
Corollary~\ref{squarefree} shows that the $n$ with $a_d(n)\ne0$
and $(24n+d)/h$ squarefree have lower density at least $v\rho_N$.

\subsection{Three rules}
We now describe the residue symbols that will give a sufficient
condition for a class to be occupied. Following Burungale and Tian
\cite[Definition~8.1]{BT}, we record these symbols in a labelled
directed graph. Let $S$ be the set of primes dividing $N$. For
an odd prime $p\nmid a$ define $[a/p]\in\F$ by $(-1)^{[a/p]}=(a/p)$.
We perform all operations on these bits in $\F$. For a squarefree
$D=p_1\cdots p_n>1$ prime to $N$, the vertex $i$ represents $p_i$.
Its label and the bits for the arrows are given by
\begin{equation}\label{labels}
 L(p_i)=(s_i,x_i),\quad s_i=[-1/p_i],\quad
 x_i=([a/p_i])_{a\in S},\qquad w_{ij}=[p_j/p_i]\quad(i\ne j).
\end{equation}
We call $s_i$ the sign and $x_i$ the mark of vertex $i$. There
is an arrow from $i$ to $j$ precisely when $w_{ij}=1$. Each label
specifies a reduced residue class modulo $v$. Indeed, the bits
for $-1$ and $2$ determine the class modulo $8$, and for $N=6$
the bit for $3$ then determines the class modulo $3$.
Quadratic reciprocity imposes the relation
\begin{equation}\label{recip}
                          w_{ij}+w_{ji}=s_i s_j.
\end{equation}
There are no further restrictions on the arrows. In fact, any
partial realization of the graph by primes can be extended while
avoiding any prescribed finite set of additional primes. This is
the part of Burungale and Tian's realization lemma
\cite[Lemma~8.2]{BT} that we need.

Suppose we have chosen distinct primes $p_1,\ldots,p_{j-1}$ for
the first $j-1$ vertices. The label at $j$ prescribes $p_j\bmod v$.
For each $i<j$, choose a nonzero residue $a_i\bmod p_i$ with
$(a_i/p_i)=(-1)^{w_{ij}}$. Since $v,p_1,\ldots,p_{j-1}$ are
pairwise coprime, the Chinese remainder theorem combines the label
condition and the congruences $p_j\equiv a_i\pmod{p_i}$ into a
single reduced residue class modulo $v\prod_{i<j}p_i$.
Dirichlet's theorem on primes in arithmetic progressions
\cite{DavenportMNT} gives infinitely many primes in this class,
so we can choose $p_j$ outside the excluded set. This choice
realizes the prescribed bits $w_{ij}$, and \eqref{recip} gives
the reverse bits $w_{ji}$. Repeating the construction realizes
the whole graph.

We call a graph \emph{ordered} if the sign-zero vertices are isolated
and the sign-one vertices can be listed with all arrows pointing
from earlier to later. Extending $L$ to positive integers prime
to $N$ by Jacobi symbols gives $L(ab)=L(a)+L(b)$. Thus
$D\equiv b\bmod v$ is equivalent to
$\sum_i L(p_i)=L(b)=(\sigma,c_*)$.

We use two operations on a labelled graph $\mathcal G$, following
Burungale and Tian \cite[Definition~8.3]{BT}. A \emph{flip} at
$i,j$ gives the graph $\mathcal G^{ij}$ by changing just the two
bits
\[
 (w_{ij},w_{ji})\longmapsto (w_{ij}+1,w_{ji}+1).
\]
When $s_i=s_j=1$, this reverses the single arrow between $i$ and
$j$. Otherwise it interchanges the configurations with no arrows
and with arrows in both directions. In either case \eqref{recip}
is preserved.

A \emph{merger} replaces $i,j$ by one vertex $m$ and discards
the arrows between them. In the resulting graph $\mathcal G/ij$
the new label is $(s_m,x_m)=(s_i+s_j,x_i+x_j)$. For every
remaining vertex $k$ we put
\[
 w_{mk}=w_{ik}+w_{jk},\qquad w_{km}=w_{ki}+w_{kj}.
\]
All other labels and arrows stay fixed. These sums express the
multiplicativity of the quadratic symbols. For instance, two
arrows from $i,j$ to $k$ cancel because $1+1=0$ in $\F$.
The merged bits satisfy \eqref{recip}, since
$w_{mk}+w_{km}=(s_i+s_j)s_k$. Both operations preserve the total label.

In their study of elliptic curves with full rational two-torsion,
Burungale and Tian \cite[Theorem~8.4]{BT} prove graph dependence,
contraction and isolation for a symbol on graphs of total label
zero. Their contraction identity has the form (M) below. Their
isolation condition requires the entire label to vanish, whereas
(Z) allows either sign at a vertex of mark zero. We construct a
test for every nonzero integral series $F\in V$. Its prescribed
total label $L(b)$ can be nonzero. We also prove the repetition rule (R), which is used in
Lemma~\ref{finite} to bound the number of vertices needed to
determine the test.

\begin{proposition}\label{graph}
For every nonzero integral series $F\in V$ there is a nonzero
$\F$-valued function $A$ on graphs satisfying \eqref{recip} with at least
one vertex, invariant under permutations of the
vertices. Writing $A(D)$ for its value on the graph of $D$, we have
\begin{equation}\label{totals}
 A(D)=1\quad\Longrightarrow\quad S_D(F)\ne0
          \quad\text{and}\quad \sum_i(s_i,x_i)=(\sigma,c_*).
\end{equation}
It obeys the following rules.
\begin{enumerate}
\item[\rm (Z)] If some vertex has mark zero and no outgoing arrow,
then $A=0$.
\item[\rm (M)] For any distinct vertices $i,j$ of $\mathcal G$,
\[
 A(\mathcal G)+A(\mathcal G^{ij})=A(\mathcal G/ij).
\]
\item[\rm (R)] On an ordered graph with at least three vertices,
$A=0$ if two sign-zero vertices have equal marks or if two
vertices consecutive in the sign-one ordering have equal marks.
\end{enumerate}
\end{proposition}

Thus a flip changes the value of $A$ exactly when the merged
graph has value one. For example, take $N=6$. Since
$23\equiv71\bmod24$, replacing $23$ by $71$ preserves both
vertex labels. The two graphs are
\[
 19\longleftarrow 23\qquad\text{and}\qquad 19\longrightarrow 71,
\]
since $[23/19]=0$, $[71/19]=1$ and all three primes are
$3\bmod4$. Merging either pair gives the single label
$L(19)+L(23)=L(5)$. Thus (M) gives
\[
                 A(19\cdot23)+A(19\cdot71)=A(5).
\]
The second summand vanishes by (Z), since $71$ has zero mark
and $[19/71]=0$. Yet for $d=5$ the coefficients of $\eta(24z)^5$
at $19\cdot23=437$ and $19\cdot71=1349$ are $-50$ and $-100$,
respectively. In particular, the class $19\cdot71$ is occupied
even though $A(19\cdot71)=0$. Thus the implication in
\eqref{totals} need not be reversible.

The repetition rule (R) is an additional arithmetic condition.
The pair identity in \cite[Proposition~7.9(4)]{OAI} concerns
invariance under the insertion of two primes satisfying certain
local conditions. Our proof of (R) in Section~\ref{graphproof}
uses the parity of the coefficients of an auxiliary series at
indices $p^{2j+1}$. Even with the total label prescribed, (Z)
and (M) alone do not imply (R).

To see this, fix $(\sigma,c_*)$ and choose a nonzero mark $a$,
taking $a=c_*$ if $c_*\ne0$. Choose a linear form $\ell$ on the
mark space with $\ell(a)=1$. Put $w_{ii}=\sum_{j\ne i}w_{ij}$ and
$W=(w_{ij})$. Consider the permutation-invariant function
\[
 B(\mathcal G)=
 \ind_{\sum_i(s_i,x_i)=(\sigma,c_*)}
 \det\bigl(W+\diag(\ell(x_1),\ldots,\ell(x_n))\bigr).
\]
A vertex as in (Z) gives a zero row. A flip at $i,j$ adds
$(e_i+e_j)(e_i+e_j)^\tp$ to the matrix, where $e_i,e_j$ are
standard basis vectors. In both matrices add row $i$ to row $j$
and column $i$ to column $j$. They now differ only at $(i,i)$,
so their determinants sum to the common minor obtained by deleting
row and column $i$. In the remaining matrix the row and column
of $j$ give the merged bits. The new diagonal entry is the sum
of the merged outgoing bits plus $\ell(x_i+x_j)$. This gives
exactly the matrix of the merged graph. The indicator is unchanged,
proving (M) for $B$.

Now take three vertices if $c_*\ne0$ and four if $c_*=0$. Give
every vertex mark $a$, give one vertex sign $\sigma$ and all
others sign zero, and draw no arrows. This ordered graph satisfies
\eqref{recip} and has the prescribed total label. The matrix is
the identity, so $B=1$, yet two sign-zero vertices have the same
mark. This violates (R).

\subsection{From graphs to integers}
To estimate how often $A(D)=1$, we first count graphs in a random
model. On $n$ vertices we choose the signs, the mark bits and one
arrow bit per pair independently and uniformly. Equation~\eqref{recip}
determines the other bit of each pair. To pass from this model to
integers $D\le X$, we need an estimate that allows $n=\omega(D)$
to grow with $X$.

\begin{lemma}\label{transfer}
For each $n\ge1$, fix a property $\mathcal E_n$ of these labelled
graphs on $n$ vertices, invariant under permutations. Let $P_n$
be its probability in the model above. Then
\begin{equation}\label{eq:transfer}
 \sum_{\substack{1<D\le X\ {\rm squarefree}\\(D,N)=1}}
 \big(\ind_{\mathcal E_{\omega(D)}}(D)-P_{\omega(D)}\big)=o(X).
\end{equation}
\end{lemma}
Here the indicator is evaluated on the graph of $D$. Watkins
\cite[Proposition~6.3]{Watkins} counts prime tuples in boxes with
prescribed residue symbols by averaging over permutations. In
Section~\ref{distribution} we prove Lemma~\ref{transfer} directly.
By symmetry, fixing the graph on any bounded number of the smallest
prime factors has a negligible effect as $n$ grows. We then estimate
the contribution of each successive prime factor.

To make the resulting estimate uniform in $F$, we show that only
finitely many events of the form $A=1$ can occur.

\begin{lemma}\label{finite}
For fixed $N$ only finitely many permutation-invariant functions
$A$ satisfy the three rules. Each is determined by its values on
graphs of size at most six. For $N=2$ and fixed total label $L(b)$
there is at most one nonzero such function if $b=3,5,7$ and at
most three if $b=1$.
\end{lemma}
\begin{proof}
Following the minimality argument of \cite[Lemma~9.3(1)]{OAI},
suppose that two such functions differ and choose a graph of
smallest size on which they disagree. Every merger gives a smaller
graph on which they agree. By (M), flipping a pair therefore preserves the disagreement.
For each pair we can choose either of the two configurations
allowed by \eqref{recip}. In particular, if a vertex had mark zero,
we could remove all its outgoing arrows, forcing both values to
vanish by (Z).

There are at most $2(2^{|S|}-1)\le6$ labels with nonzero mark.
If the graph had more than six vertices, two would have the same
label. By flips we could make the graph ordered, placing these
vertices consecutively if their sign is one. Rule (R) would then
force both values to vanish. Hence agreement on graphs of size at
most six implies agreement everywhere. Since there are only
finitely many such graphs, there are only finitely many functions.

For $N=2$, suppose both functions vanish unless the total label is
$L(b)$. The only labels with nonzero mark are $L(3)=(1,1)$ and
$L(5)=(0,1)$. The same argument with (R) now bounds the size of a
smallest graph of disagreement by two. Adding the labels gives
the following possibilities for its vertex residues modulo eight.
\begin{equation}\label{smalltests}
\begin{array}{c|cccc}
 b&3&5&7&1\\ \hline
 \text{residues}&\{3\}&\{5\}&\{3,5\}&
                  \{3,3\}\ \text{or}\ \{5,5\}
\end{array}
\end{equation}
For each multiset of size two in \eqref{smalltests} we need only
one choice of arrows, since a smallest disagreement persists under
every flip. Thus for $b=3,5,7$ a single bit determines the function.
Comparing with the zero function shows that any nonzero function
takes the value one on every graph in its column. For $b=1$ the
two bits allow at most three nonzero functions.
\end{proof}

By the Euler product, the squarefree integers coprime to $N$ have
density $\delta_N=(6/\pi^2)\prod_{p\mid N}p/(p+1)$, so
$\delta_6=3/\pi^2$ and $\delta_2=4/\pi^2$.
Suppose that every $A$ supplied by Proposition~\ref{graph} satisfies
$\Pr(A=1)\ge\gamma_N-o(1)$ as $n\to\infty$. By
Lemma~\ref{transfer}, the number of squarefree $D<Y$ prime to $N$
with $A(D)=1$ differs from the sum of these probabilities at
$n=\omega(D)$ by $o(Y)$. Integers with bounded $\omega(D)$ have
density zero, as we recall in Section~\ref{distribution}. The
count is therefore at least $(\delta_N\gamma_N-o(1))Y$, and
\eqref{totals} gives \eqref{eq:liftcount} with
$\rho_N=\delta_N\gamma_N$. By Lemma~\ref{finite} we may take the
maximum of the errors over a finite set of functions depending
only on $N$. This gives the asserted uniformity in the weight and
the coefficients of $F$.

\section{A positive proportion from the three rules}\label{basic}

Here and in Sections~\ref{edges} and~\ref{marks}, let $A$ be a nonzero
permutation-invariant function satisfying (Z), (M), and (R), supported
on graphs of total label $(\sigma,c_*)$ as in \eqref{totals}.
We bound the probability that $A=1$ in two stages. First we fix the signs and arrows and vary
the marks. We then choose marks supported on a few vertices and
ask how often the signs and arrows give $A=1$ for this choice.
Inequality~\eqref{bridge} below links the two estimates.

\subsection{Varying the marks}
Every function of bits has a unique multilinear polynomial
representative over $\F$. Indeed, we can expand in each bit in
turn using $f(t)=f(0)+t(f(1)+f(0))$. A nonzero multilinear
polynomial of degree $e$ takes the value one on at least
$2^{-e}$ of the inputs. To see this, choose a monomial of degree
$e$ and fix all variables outside it. Its coefficient remains
nonzero, so at least one of the $2^e$ assignments to its variables
gives the value one.

Fix all signs and arrows. For $N=6$ write $x_i=(X_i,Y_i)$ and
write a monomial as $X_IY_J$ with $X_I=\prod_{i\in I}X_i$ and
likewise for $Y_J$. Call $I\cap J$ the mixed positions and
$I\mathbin{\triangle}J$ the single positions.

\begin{lemma}\label{degree}
For $N=2$ the degree of $A$ in the marks is at most four.
For $N=6$, in every common basis of the mark space, every
monomial of $A$ satisfies
\[
                 |I|,|J|\le5,\qquad |I\cap J|\le2 .
\]
\end{lemma}
\begin{proof}
A common change of basis preserves the three rules. We argue by
induction on the number of vertices, the bounds being immediate
for one or two vertices. By (M), flipping a pair $i,j$ adds the
polynomial of a smaller graph with the merged mark replaced
by $x_i+x_j$. This substitution cannot increase either coordinate
degree or the number of mixed positions. By induction, the
coefficient of any monomial violating a bound is therefore
unchanged by every flip. To show that it vanishes, we may work
with any ordered graph having the given signs.

To extract the coefficient, sum $A$ modulo two over the following
sets of allowed marks, using the first two columns for $N=2$.
\[
 \begin{array}{c|cccc}
 \text{factor}&1&X_i&Y_i&X_iY_i\\ \hline
 \text{marks}&\{0\}&\{0,e_1\}&\{0,e_2\}&\F^2
 \end{array}
\]
Consider two positions of the same sign with the same allowed set
$B$. If their sign is zero, equal marks give zero by (R), while
unequal marks cancel in pairs upon interchanging the two isolated
vertices. If their sign is one, we can place them consecutively.
Equal marks again give zero by (R). Interchanging distinct marks
$x,y\in B$ amounts, up to relabelling, to flipping this pair.
By (M) their two orders contribute the value on the merged graph.
The merged vertex has sign zero and mark $x+y$. It is isolated
because the two positions have identical arrows to all the others.

Among three mixed positions, two have the same sign. Their total
contribution is zero even in the sign-one case, since for $B=\F^2$
each nonzero sum occurs twice among unordered pairs. Now suppose
$|I|\ge6$ and there are at most two mixed positions. Choose four
$X$-only positions. Each of sign zero must have mark $e_1$ by (Z).
Pair as many of the sign-one positions as possible, placing each
pair consecutively. Each such pair contributes one isolated vertex
marked $e_1$. We thus obtain at least two equal isolated vertices.
At least three vertices remain, since we started with at least six
and made at most two mergers. Rule (R) therefore gives zero.
This proves the bound for $I$, and the same proof works for $J$.
With one mark bit, five single positions suffice for this argument,
again leaving at least three vertices.
\end{proof}

For signs $s$, free arrow bits $w$ and marks $x$, set
$\beta_6^{(0)}=2^{-10}$, $\beta_2^{(0)}=2^{-4}$. Lemma~\ref{degree}
gives, for every fixed assignment $x^*$,
\begin{equation}\label{bridge}
 \Pr(A=1)\ge \beta_N^{(0)}
 \Pr_{s,w}\big(A(s,w,\cdot)\not\equiv0\big)
 \ge \beta_N^{(0)}\Pr_{s,w}\big(A(s,w,x^*)=1\big).
\end{equation}
The last probability involves only the signs and arrows. Thus we can
choose $x^*$ with very few nonzero marks, regardless of how
unlikely that particular assignment is under the uniform measure.

\subsection{Leaving the root signs free}
Choose a graph with the fewest vertices among those with $A=1$ and
call its $\ell\le6$ vertices \emph{roots}. By minimality every
merger gives zero, so (M) makes the value independent of the
arrows. No root can have mark zero, since we could then remove
its outgoing arrows and apply (Z).

In fact $A$ vanishes on every graph with fewer than $\ell$ nonzero
marks. We argue by induction on the number of vertices. Minimality
settles the case of fewer than $\ell$ vertices. Otherwise there is
a vertex of mark zero. Every merger still has too few nonzero
marks, so by induction and (M) we can remove all outgoing arrows
at this vertex without changing $A$. Rule (Z) now gives zero.

For $x^*$ we assign the chosen marks to the first $\ell$ vertices
and zero to the set $O$ of remaining vertices. Arrows between
roots have no effect since merging two roots decreases the
number of nonzero marks. Denote the root signs by $t=(t_1,\ldots,t_{\ell})$
and the sign vector on $O$ by $u$. On the roots alone the value
is a nonzero polynomial $\Phi(t)$ of degree $d_0\le3$.
For $\ell\ge3$, equal marks with equal signs force zero by (R) since
we may order the graph at will. Hence each mark occurs at most
twice. For each repeated mark only the sum of the
two corresponding signs matters. Equal signs give zero and
opposite signs can be interchanged. Thus $\Phi$ depends on at
most one bit per distinct nonzero mark, of which there are at
most three. For $\ell\le2$ the degree bound is immediate.

For each pair meeting exactly one root, take the bit directed
towards the root as the free bit. Conditional on the signs this
merely translates the original free bits by constants. Thus, fixing
$u$ and the outgoing bits at vertices in $O$ leaves $t$ uniform.
Form the matrix $Q$ indexed by $O$ with
\begin{equation}\label{Q}
 Q_{ij}=w_{ij}\quad(i\ne j),\qquad Q_{ii}=\sum_{j\ne i}w_{ij},
\end{equation}
where the sum includes the roots. For related determinant formulas
see OpenAI \cite[Lemma~8.5]{OAI} and Burungale and Tian
\cite[Definition~8.7 and Lemma~8.8]{BT}. The auxiliary vertices
in the latter have label zero. Here the vertices of $O$ have mark zero but may
have sign one, so reciprocity allows $Q$ to be nonsymmetric.

For instance, with just one root
and two other vertices sending bits $a,b$ to it, write $x,y$ for
the bits between those two vertices. Then
\[
      \det\begin{pmatrix}a+x&x\\y&b+y\end{pmatrix}
          =ab+ay+bx.
\]
Flipping $x,y$ adds $a+b$, the bit from the merged vertex to the
root. The next lemma uses this relation between flipping and
merging to identify the leading part of $A$ for any size of $Q$.

\begin{lemma}\label{leading}
The polynomial $A(s,w,x^*)$ in $t$ has degree at most $d_0$,
and its homogeneous part of degree $d_0$ is $\det Q$ times the
homogeneous part of degree $d_0$ of $\Phi$.
\end{lemma}
\begin{proof}
We induct on $|O|$. For $O$ empty the assertion follows from the
definition of $\Phi$ and the empty determinant convention.
For the induction step, consider a flip of a pair $i,j$ with
$i\in O$. By (M) the change in $A$ is its value after contraction.
After contraction, each $a\in O\setminus\{i,j\}$
has bit $w_{ai}+w_{aj}$ towards the merged vertex, independent
of $t$. If $j$ is a root, its sign becomes $t_j+u_i$.
Such a translation preserves the highest homogeneous part.
Thus no coefficient above degree $d_0$ changes. In degree $d_0$
the change is the smaller determinant times the degree-$d_0$
part of $\Phi$.

The determinant of $Q$ obeys the same rule. If $j$ is a root,
only $Q_{ii}$ changes. If $j\in O$, the flip changes all four
entries in the block indexed by $i,j$. In the matrices before
and after the flip we add row $i$ to row $j$ and column $i$ to
column $j$. These operations preserve both determinants and leave
the two matrices differing only at $(i,i)$. In either case,
expansion along row $i$ shows that the change in the determinant
is the minor obtained by deleting row and column $i$. This is the
determinant of the contracted matrix. In particular, when $j\in O$
its new diagonal entry at $j$ is $Q_{ii}+Q_{ij}+Q_{ji}+Q_{jj}$.
Thus the proposed leading part and the actual leading part change
by the same amount under each flip. We can now flip pairs meeting
$i$ until all its outgoing bits vanish. Then $A=0$ by (Z), and
$\det Q=0$ because row $i$ is zero. Reversing the flips proves
both assertions.
\end{proof}

\subsection{A first lower bound}
Conditional on $u$, the upper triangle of $Q$, including the diagonal,
consists of independent fair bits. For each row one free bit to a root
supplies its diagonal. The lower triangle is prescribed by
\begin{equation}\label{J}
                    Q+Q^\tp=uu^\tp+\diag(u)=:J .
\end{equation}
We first record a useful consequence of this distribution. If $B$
is uniform subject to $B+B^\tp$ being fixed, then $Bx$ is uniform
for each nonzero vector $x$. Indeed, choose $i$ with $x_i=1$.
After fixing the entries away from row and column $i$, we can
prescribe all coordinates of $Bx$ other than the $i$th by varying
the off-diagonal pairs meeting $i$. The remaining bit $B_{ii}$
then determines the $i$th coordinate.

With probability $1-o(1)$ some $u_i=0$. Put this vertex last, so
$Q=(\begin{smallmatrix}B&c\\ c^\tp&e\end{smallmatrix})$
with $c,e$ independent and uniform. Let $m$ be the size of $B$ and put
$a=\Pr(B\text{ invertible})$ and $b'=\Pr(\dim\ker B\ge2)$.
Each nonzero vector lies in $\ker B$ with probability $2^{-m}$.
Counting kernel vectors gives
\[
 a+2(1-a-b')+4b'\le\mathbb E|\ker B|=2-2^{-m}<2.
\]
Thus $2b'\le a$. If $B$ is invertible, exactly one value of $e$ makes $Q$
invertible. In corank one it suffices that $c$ pair to one with both
kernel generators, left and right. Pairing the first block equation with the left generator forces
the last coordinate of a kernel vector to vanish, and the last row
then excludes the right generator. The conditions hold together
with probability at least $1/4$, even when the two generators coincide.
Thus the conditional probability of invertibility is at least
$a/2+(1-a-b')/4\ge1/4$.

When $Q$ is invertible Lemma~\ref{leading} gives a nonzero polynomial
in $t$ of degree at most three. Hence
\begin{equation}\label{early}
 \Pr(A=1)\ge\beta_N^{(0)}\,2^{-3}(1/4-o(1)).
\end{equation}
Lemma~\ref{transfer} converts \eqref{early} into the lower
density bound $\delta_N\beta_N^{(0)}/32$ for occupied classes.
Substituting this bound for $\rho_N$ in \eqref{master} gives
\[
 \liminf_{X\to\infty}\inf_P\frac{N_{d,P}(X)}X
 \ge\frac1{\pi^2(d-1)^2}
 \begin{cases}9/256&3\nmid d,\\4&3\mid d.\end{cases}
\]
Here and below the infimum is over the polynomials in \eqref{uniform}.
Thus Proposition~\ref{graph} and Lemma~\ref{transfer} already
suffice for the classification in Corollary~\ref{classification}.

\section{Divisibility in a Hecke span}\label{arith}

Throughout Sections~\ref{arith} and~\ref{graphproof}, fix a nonzero
$F\in V$ with integral coefficients. The letters $D,U$ denote
positive squarefree integers prime to $N$, including $1$.
Our goal is to assign a parity to each $D>1$ as in
Proposition~\ref{graph}. The two requirements on the coefficient
column $\GG=\sum_n\va(n)q^n$ play different roles. We need
$\va(D)\ne0$ exactly when the class is occupied, so that a single
index detects the whole class. We also need $2^{\omega(D)}\mid\va(D)$
after a fixed scaling, so that dividing out one factor of two per
prime makes sense. The first requirement follows from the Hecke
recurrence. The second will use the same recurrence modulo eight.

\subsection{Integral coordinates}
If $F$ were a simultaneous eigenform, its Hecke recurrence would
already propagate vanishing at $D$ to the entire class. For a
general $F$, applying a Hecke operator can introduce a new form.
We therefore need a basis in which all these operators can be
used together, with control of their entries modulo eight.

For level one, Hatada \cite[Proposition~(2.1),
especially~(2.1.1)]{Hatada} established the corresponding
matrix congruence modulo eight using period integrals.
Coleman and Stein \cite[Theorem~3.1]{CS} extended the
eigenvalue congruence to newforms of finite slope and
$2$-power level. We require the following version for
levels $4$ and $12$.

\begin{lemma}\label{matrix}
For every even $j\ge2$ there is an injective complex linear map
$C:S_{j+2}(\Gamma_0(2N))\to\C^e$ such that, for every $p\nmid N$,
\[
 C(T_pf)=((1+p)I+8M_p)C(f),\qquad M_p\in{\rm Mat}_e(\Z).
\]
\end{lemma}
We prove Lemma~\ref{matrix} in Appendix~\ref{period} using
integrals between cusps. To obtain coordinates for $V$, we apply
it to the Shimura lifts with $j=2k-2$, viewing forms of level $N$
as forms of level $2N$. By \eqref{eq:class} the lifts together
are injective. In fact those with $D\le d/h$ suffice. For
$G(z)=\eta(vz)^rH(vz)\ne0$, the valence formula at level one gives
$\operatorname{ord}_\infty H\le(d-r)/24$, so the first index of
$G$ is at most $r/h+v(d-r)/24=d/h$. Its squarefree part provides
a nonzero lift by \eqref{eq:class}.

In the combined
coordinates $(C(S_D(G)))_{D\le d/h}$ each operator
\[
              L_p=(T_{p^2}-\xi(p)(1+p)I)/8
\]
acts by an integer matrix, by \eqref{lift}. Thus the $\Z$-span
of the products of the $L_p$ applied to $F$, including the empty
product, is free of finite rank. Indeed, if $E$ is the additive
group generated by the finitely many coordinates of $F$, this
span embeds in a finite product of copies of $E$.

Choose a $\Z$-basis of this span. By \eqref{hecke}, the only
denominators introduced by the $L_p$ are powers of two. Since
the basis is finite, one power of two clears them all. We place
the scaled basis in a column $\GG$.
Stability under the $L_p$ gives integral matrices $\Lambda_p$
for $T_{p^2}$. These commute by $\Z$-linear independence of the
scaled basis, and we have
\begin{equation}\label{col}
 \va(p^2n)=(\Lambda_p-t_p(n)I)\va(n)-p^{2k-1}\va(n/p^2),
 \qquad \Lambda_p\equiv \xi(p)(1+p)I\pmod8.
\end{equation}
Scalars in matrix formulas stand for scalar matrices. We claim that
\begin{equation}\label{detection}
              \va(D)\ne0\quad\Longleftrightarrow\quad S_D(F)\ne0.
\end{equation}
Indeed, if $F$ vanishes on the class $D$, then \eqref{hecke}
preserves this vanishing, so all entries of $\GG$ vanish on the
class. Conversely, if $\va(D)=0$, induction on $u$ in \eqref{col}
gives $\va(Du^2)=0$ for $(u,N)=1$, and the other indices vanish
automatically. Since $F$ lies in the rational span of the column,
it too vanishes on the class. This proves \eqref{detection}
by \eqref{eq:class}.

In Section~\ref{graphproof} we will need $\va(D)\ne0$ for some
$D>1$. This follows from \eqref{detection} and the theorem of
Vign\'eras \cite[Th\'eor\`eme~3]{Vig} (see also \cite[\S1]{Bru}).
Since $k\ge2$, the support of $0\ne F\in S_{k+1/2}(\Gamma_1(v^2))$
meets infinitely many square classes. For our purpose it suffices
to exclude support on the single class $D=1$. For $\eta(vz)^d$
itself, with $h=(d,24)$, this follows directly from the nonzero
coefficients $1,-d,d(d-3)/2$
at $d/h,d/h+v,d/h+2v$. Three positive odd squares in progression
with step $8$ or $24$ must be $1,25,49$, by factoring their
differences, and here that would force $d=1$.

\subsection{A lemma on coefficients at primes}
We next determine which quadratic residue symbols can affect the
parity of a coefficient at a prime. In our applications the primes
of $U$ will be fixed and one further prime $q$ will vary. Write
\[
              \ell_U(q)=(L(q),([p/q])_{p\mid U}),\qquad q\nmid NU .
\]
This list consists of the label of $q$ and its outgoing bits to
the primes of $U$. We use $q$ for a prime in such lists and for
the Fourier variable in series.

\begin{lemma}\label{prime}
Let $H\in S_w(\Gamma_0(M),\chi)$ have integral coefficients,
where $w\ge2$ is an integer and $\chi^2=1$ on units. Suppose
all primes of $M$ divide $NV_0$, where $V_0$ is squarefree and
coprime to $N$. Call primes outside $NV_0$ fresh, allowing any
further finite exclusions.
If $H[qq']$ is even for all distinct fresh primes, there is a function $f$ such that
\[
 H[q]\equiv f(\ell_{V_0}(q))\pmod2,\qquad f(1,0,\ldots,0)=0.
\]
Suppose $p\mid V_0$, $p\parallel M$ and $p$ divides the conductor of $\chi$.
Separate its bit by writing $f(x,i)$, and put $t=\ell_{V_0/p}(p)$.
\begin{enumerate}
\item If $H[pq]\equiv g(\ell_{V_0}(q))\pmod2$ for fresh $q$, then
\begin{equation}\label{flip}
 f(x,0)+f(x,1)=g(x+t,0)+g(x+t,1).
\end{equation}
\item If $H[p^{2j+1}]$ is even for every $j\ge0$, then $f(t,0)=f(t,1)=0$.
\end{enumerate}
\end{lemma}
The proof is in Appendix~\ref{trace}. We shall use \eqref{flip}
in two ways. In the divisibility argument $H[pq]$ will be even.
Then $g=0$, so changing the $p$-bit has no effect on $f$.
In the proof of (M) the parity of $H[pq]$ will contain the factor
$[q/p]$. The two terms on the right then recover the value on
a graph with one fewer vertex.

\subsection{An auxiliary series}
We want a series whose coefficient at a prime $q\nmid NU$ is
$\va(Uq)$. The operator $\prod_{p\mid U}U_p$, where
$(U_pG)[n]=G[pn]$, gives the desired coefficient. The difficulty
is that at multiples of $p\mid U$ this operator may reduce the
number of primes in the squarefree part. For example, writing
$U'=U/p$, we obtain at index $pq$ the coefficient
\[
       \va(p^2U'q)=(\Lambda_p-t_p(U'q))\va(U'q).
\]
Here the squarefree part is $U'q$, and at index $p$ it is just
$U'$. In either case the squarefree part has lost the prime $p$,
so a divisibility bound based on that part alone would give one
factor of two too few.

To recover this factor, we correct the coefficients at multiples
of $p$ using $(V_pG)[n]=G[n/p]$. Burungale and Tian
\cite[\S\S7.4.1--7.4.2, Lemma~7.10]{BT} combine $U_p$ and $V_p$
to exploit the parity of differences in a scalar Hecke recurrence.
Here we choose a matrix coefficient $c_p$ so that the correction
cancels the displayed expression when $q$ is replaced by $1$.
Specifically, let
\[
  B_U=\prod_{p\mid U}(U_p-c_pV_p)\GG,\qquad
  c_p=\Lambda_p-t_p(U/p).
\]
For $(n,U)=1$ we still have $B_U[n]=\va(Un)$. At $pq$ we obtain
\begin{equation}\label{pq}
 B_U[pq]=\va(p^2U'q)-c_p\va(U'q)
        =t_p(U')\big(1-(q/p)\big)\va(U'q).
\end{equation}
The correction has cancelled the entire matrix $\Lambda_p$.
Since $t_p(U')$ is odd, dividing the scalar factor on the right
by two and reducing modulo two gives exactly the arrow $[q/p]$.

The eventual division by a power of two requires the same gain
at every index. For $(n,N)=1$ write $n=Jtu^2$ with $J\mid U$, $t$
squarefree and $(t,U)=1$. The identity
\[
                 Un=\underbrace{(U/J)t}_{D}\,(Ju)^2
\]
shows that the primes lost from the squarefree part are precisely
those dividing $J$. For each $p\nmid N$ set $b_0=I$,
$b_1=\Lambda_p-t_p(D)$ and
$b_{j+1}=\Lambda_pb_j-p^{2k-1}b_{j-1}$ for $j\ge1$.
By \eqref{col}, $\va(Dy^2)=(\prod_{p^j\parallel y}b_j)\va(D)$
for $(y,N)=1$. Hence
\begin{equation}\label{prod}
 B_U[n]=\prod_{p^j\parallel Ju}(b_j-c_pb_{j-1})\,\va(D),
 \qquad c_p=0\ \text{for }p\nmid U .
\end{equation}
Here $b_j$ depends on $p,D$. Indeed, choosing $V_p$ precisely
for primes dividing $Z$ gives the term
$(\prod_{p\mid Z}(-c_p))\va(D(Ju/Z)^2)$ for $Z\mid(U,Ju)$.
If $(n,N)>1$, then $\va(n)=B_U[n]=0$.

\begin{lemma}\label{gain}
For $p\mid J$ the factor at $p$ in \eqref{prod} is even.
If $\sym Dp=\sym{U/p}p$, it is divisible by four, and even by eight if $p\equiv3\bmod4$ or $(\frac{U/p}{p})=1$.
\end{lemma}
\begin{proof}
Put $t_0=t_p(U/p)$ and $e_j=b_{j+1}-c_pb_j$. Using $pt_0^2=p^{2k-1}$ gives
\[
 e_0=t_0-t_p(D),\qquad
 e_{j+1}=t_0e_j+t_0\big(\Lambda_p-(p+1)t_0\big)b_j .
\]
Here $t_0,t_p(D)$ are odd and are equal when the symbols match.
By \eqref{col} the bracket is congruent to
$(p+1)(\xi(p)-t_0)$ modulo eight. Both factors are even. If
$4\mid p+1$ this suffices for divisibility by eight. If
$p\equiv1\bmod4$ and $(\frac{U/p}{p})=1$, the same conclusion
follows from $t_0\equiv\psi(p)=\xi(p)\pmod4$.
\end{proof}

To apply Lemma~\ref{prime} we also need an integral weight and
control of the level and character at each $p\mid U$. Put
$\theta=1+2\sum_{j\ge1}q^{j^2}$. By the formulas of James and Ono
\cite[(2.1)--(2.2), Proposition~3]{JO}, both $U_p$ and $V_p$
multiply the allowed level by $p$ and the character on units
by $(p/\cdot)$.
Thus $\theta B_U$ is a column of cusp forms of weight $k+1$,
level $v^2U$ and character $\psi(\cdot)(U/\cdot)\chi_{-4}^{k+1}$.
By reciprocity the local character at each $p\mid U$ is
$(\cdot/p)$. Thus $p$ divides the conductor and occurs exactly
once in the level. We use $\theta\equiv1\bmod2$ only after
checking integrality of the series it multiplies.

\subsection{A maximal counterexample}
Write $\nu$ for the minimum of the $2$-adic valuations of the
entries of a column and set $\nu(0)=\infty$. Multiplying $\GG$
by a fixed power of two does not affect \eqref{col} or \eqref{detection}.

\begin{proposition}\label{divisibility}
After multiplying $\GG$ by $2^8$, we have
$\nu(\va(D))\ge \omega(D)$ for every $D$.
\end{proposition}
\begin{proof}
We prove $\nu(\va(D))\ge\min(\omega(D),r_0)$ simultaneously
for all $D$. The scaling gives the initial case $r_0=8$.
Assume the assertion at $r_0$. A counterexample at $r_0+1$ would
have a factorization
\[
 D=UY,\qquad \omega(U)=r_0,\quad Y>1,\qquad \nu(\va(UY))=r_0.
\]

We shall choose the factors in two stages. First we want the
primes in $U$ to represent as many different labels as possible.
We will force a prime of $Y$ to have a new label, and then move
it into $U$ in place of a repeated label. To force the new label,
we need the hypothesis on products of two fresh primes in
Lemma~\ref{prime}. This is why, after fixing $U$, we shall
maximize $\omega(Y)$. Replacing one prime of such a $Y$ by two
fresh primes can no longer give a counterexample.

We therefore fix $U$ maximizing the number of distinct labels over
all factorizations of all counterexamples. This maximum exists
since there are at most eight labels.
We first check that $B_U/2^{r_0}$ is integral.
In \eqref{prod} the squarefree part $(U/J)t$ has
$r_0-\omega(J)+\omega(t)$ prime factors, so induction supplies at least
$r_0-\omega(J)$ factors of two and Lemma~\ref{gain} supplies the rest.
Put $H=\theta B_U/2^{r_0}$. Since $H\equiv B_U/2^{r_0}\bmod2$,
for squarefree $W$ prime to $NU$ we have
\begin{equation}\label{kill}
 H[W]\equiv\va(UW)/2^{r_0},\qquad H[p^{2j+1}W]\equiv0\pmod2 .
\end{equation}
The first congruence follows from $B_U[W]=\va(UW)$. In the
second, $p\mid U$ and $j\ge0$, so $J=p$ in \eqref{prod}.
If $W>1$, $\va((U/p)W)$ supplies $r_0$ powers of two and the
factor at $p$ supplies one more. If $W=1$, the respective bounds
are $r_0-1$ and two, since the symbols match.

For this fixed $U$ we must still show that $\omega(Y)$ is bounded.
The key is that the columns $T_qH\bmod2$ distinguish all primes
$q\mid Y$. At $q\nmid NU$ the integral-weight Hecke formula gives
\[
            (T_q H)[m]\equiv H[qm]+H[m/q]\pmod2 .
\]
Only finitely many $T_qH\bmod2$ occur for $q\nmid NU$.
Indeed, integral forms in this fixed space embed in $\Z^m$
by finitely many Fourier coefficients. Their additive group
is therefore finitely generated, with finite quotient modulo
twice the group. To distinguish the columns for
$p,q\mid Y$, consider the coefficient of $T_qH$ at $Y/p$.
If $q=p$, it is $H[Y]\ne0\bmod2$ by the counterexample
assumption. If $q\ne p$, put $W=Y/(pq)$.
As $Wq^2$ is prime to $U$, we obtain
\[
 H[Wq^2]+H[W]\equiv
 \big(\Lambda_q-t_q(UW)I+I\big)\frac{\va(UW)}{2^{r_0}}
 \equiv0\pmod2
\]
by \eqref{col}, since $q\nmid UW$ and the fraction is integral.
Thus $T_qH$ is distinguished from the other columns by its value
at $Y/q$. The finite number of possible columns bounds $\omega(Y)$.
We can therefore choose $Y$ maximizing $\omega(Y)$ for our fixed
$U$.

To find a new label, fix $q\mid Y$, set $W=Y/q$, and put
$H_W=(\prod_{a\mid W,\ a\ {\rm prime}} T_a)H$.
For $(n,W)=1$ we have $H_W[n]=H[Wn]$. For distinct primes
$r,r'\nmid NUW$, an odd entry of $H[Wrr']$ would give
$\nu(\va(UWrr'))=r_0$ by \eqref{kill}, whereas
$\omega(Wrr')=\omega(Y)+1$. This contradicts maximality.
Hence $H_W[rr']$ is even, as required to apply Lemma~\ref{prime}
entrywise with $V_0=U$, excluding the primes of $W$.
For every $p\mid U$, \eqref{kill} gives $H_W[pr]\equiv0\bmod2$
at every fresh prime $r$, so the function $g$ in \eqref{flip}
vanishes. Thus $f$ is
independent of every $p$-bit and depends only on the label.
The second part of the lemma applies since $H_W[p^{2j+1}]$
is even by \eqref{kill}. It gives $H_W[q]\equiv0\bmod2$ if
$L(q)=L(p)$ for any $p\mid U$.

Since $H_W[q]=H[Y]\not\equiv0\bmod2$, the label of $q$ is new.
At most seven labels can therefore occur on $U$. But $\omega(U)\ge8$,
so some label occurs twice. Exchanging one such prime with $q$
keeps $UY$ unchanged and increases the number of labels on $U$.
This contradicts the maximality of the number of labels on $U$.
\end{proof}

\section{The parity of a square class}\label{graphproof}
\begin{proof}[Proof of Proposition~\ref{graph}]
The quotients $\va(D)/2^{\omega(D)}$ are now integral, but they
might all be even. We remove their largest common power of two
over $D>1$. The minimum below exists by Proposition~\ref{divisibility}
and is finite by \eqref{detection} and the existence of an occupied
class $D>1$. Choose a coordinate $i$ attaining the minimum at one
such $D$, and put
\[
 \mu=\min_{D>1}\big(\nu(\va(D))-\omega(D)\big),\qquad
 A(D)=\frac{\va_i(D)}{2^{\mu+\omega(D)}}\pmod2 .
\]
The coordinate $i$ is fixed from now on. This choice makes $A$
nonzero, and \eqref{detection} shows that $A(D)=1$ implies
occupancy. In that case $D\equiv b\bmod v$ by \eqref{eq:class},
so additivity of $L$ proves \eqref{totals}.

We first show that $A$ depends only on the labelled graph.
Keeping $U$ fixed, we will vary a prime $q\nmid NU$ in $D=Uq$
and apply Lemma~\ref{prime}. For this purpose put
$B'_U=2^{-\mu-\omega(U)}B_U$. By \eqref{prod} and Lemma~\ref{gain},
\begin{equation}\label{extra}
 2^{\omega(t)}\mid B'_U[Jtu^2]\quad\text{when }(U/J)t>1 .
\end{equation}
Indeed, $\va((U/J)t)$ contributes at least
$\mu+\omega(U)-\omega(J)+\omega(t)$ powers of two and the factors at $J$
contribute at least $\omega(J)$ more. The exception $J=U,t=1$
comes from $\va(1)$, which the minimum did not involve.

At a prime $q\nmid NU$ the parity we want is that of
$B'_U[q]_i/2$. To apply Lemma~\ref{prime}, we must justify this
division for an entire series. When $t>1$, \eqref{extra} gives
the required factor of two. When $t=1$, evenness is no longer
guaranteed, and the exceptional terms at $Uu^2$ may even have
denominators. Following the proof of the Fundamental Lemma of
Ono and Skinner~\cite{OS}, we use a quadratic twist to remove
all terms with indices $Ju^2$ for $J\mid U$.

For any finite list of candidate primes $q\nmid NU$, choose an
auxiliary prime $R\equiv3\bmod4$ outside this list and prime to
$NU$ such that $\delta(n)=(n/R)$ satisfies
\[
       \delta(p)=1\quad(p\mid U),\qquad
       \delta(q)=-1\quad(q\text{ a candidate}).
\]
Since $R\equiv3\bmod4$, reciprocity turns these conditions into
prescribed values of $(R/p)$ and $(R/q)$. As in
Section~\ref{series}, the Chinese remainder theorem combines
suitable residues at these primes with the class $3\bmod4$.
Dirichlet's theorem then gives infinitely many choices for $R$.

Twisting by $\delta$ multiplies the coefficient at $n$ by
$\delta(n)$. Thus the projection $\Pi_R B=(B\otimes\delta^2-B\otimes\delta)/2$
retains just the indices with $\delta(n)=-1$. This keeps the
candidate primes and removes every $Ju^2$ with $J\mid U$.
We can therefore form
\begin{equation}\label{project}
                     H=\theta\,(\Pi_R B'_U)_i/2 .
\end{equation}
The principal character $\delta^2$ modulo $R$ removes multiples
of $R$, so $B\otimes\delta^2=(1-V_RU_R)B$. The operator formulas
in \cite[Proposition~3]{JO} and the quadratic twist formula
in \cite[\S2(iv)]{Bru} put both terms at level $v^2UR^2$
with the same induced character and preserve cuspidality. Each $p\mid U$ still occurs
exactly once in the level and divides the character conductor. A retained index $Jtu^2$ has $t>1$, since every divisor
of $U$ is a square modulo $R$. Thus \eqref{extra} gives integrality
of $(\Pi_R B'_U)_i/2$, and $H$ has the same parity. At a product of
distinct fresh primes, a retained term has $\omega(t)=2$ and remains even.
Lemma~\ref{prime} therefore applies with $V_0=UR$.

For candidates we have
\[
        H[q]\equiv \frac{\va_i(Uq)}{2^{\mu+\omega(U)+1}}\equiv A(Uq)\pmod2,
       \qquad [R/q]=1+[-1/q].
\]
In particular, the sign determines the extra bit $[R/q]$.
Lemma~\ref{prime} now shows that replacing one prime by another
with the same label and arrows preserves $A$.

To pass from a single replacement to two arbitrary realizations of
the same graph, we use the argument of Burungale and Tian
\cite[\S8.2.2]{BT}. For two disjoint realizations, choose a third,
disjoint from both, prescribing the same labels and arrows.
At each pair of distinct positions, prescribe the arrows between
the new and either old realization to agree with those of the
graph. Section~\ref{series} guarantees that these prescriptions
can be met. We can thus replace the primes of either realization
one at a time by the new primes, preserving $A$ at each step.
If the original realizations overlap, we first compare each with
a realization disjoint from both.

We next verify the merging rule (M).
To flip a pair $p,q$, take $p\mid U$ and set $U'=U/p$.
Include both choices of $q$ in the candidate list above. For
a fresh prime $u$ with $\delta(u)=-1$, \eqref{pq} gives
\[
 \frac{B'_U[pu]_i}{2}
 =t_p(U')\,\frac{1-(u/p)}{2}\,
    \frac{\va_i(U'u)}{2^{\mu+\omega(U'u)}} ,
\]
since $\omega(U'u)=\omega(U)$. As $t_p(U')$ is odd, for every
fresh $u$ we obtain
\[
 H[pu]\equiv
 \begin{cases}
 [u/p]\, A(U'u)&\delta(u)=-1,\\
 0&\delta(u)=1
 \end{cases}
 \pmod2 .
\]
The list $\ell_{UR}(u)$ determines $\delta(u)$ and $[u/p]$ by
reciprocity, and it determines the graph of $U'u$. Hence the
right side depends only on the list, as required in \eqref{flip}.
The left side of that formula adds the values before and after the flip.
On the right we take two primes $u$ with
\[
 \ell_{U'}(u)=\ell_{U'}(q)+\ell_{U'}(p),\qquad
 \delta(u)=-1,\qquad [p/u]=0,\ 1\quad\text{respectively}.
\]
The shift by the list of $p$ preserves $\delta(u)=-1$ because
$[u/R]=[-1/u]+[R/u]$ and $[p/R]=0$. In both cases $U'u$
realizes the merged graph. The two factors $[u/p]$ are opposite
by reciprocity, so the sum on the right of \eqref{flip} is
precisely the value of $A$ on the merged graph. This proves (M).

For (Z), first suppose that $q$ has sign one, mark zero and
no outgoing arrows. Then $[R/q]=0$, so the list $\ell_{UR}(q)$
starts with $1$ followed by zeros. Lemma~\ref{prime} gives
$A(Uq)=0$. For sign zero, split the vertex into two sign-one
vertices of mark zero with no outgoing arrows to the old
vertices. Give the pair a single arrow. Flipping the pair merely
interchanges its vertices, so (M) gives zero for the original
graph.

To prove (R) we use the second part of Lemma~\ref{prime}.
In an ordered graph with at least three vertices, remove one
vertex of a pair as in (R). Realize the remaining graph by $U$
and let $p\mid U$ represent the other vertex of the pair.
We need $H[p^{2j+1}]$ to be even for all $j\ge0$, and the
replacement prime $q$ must agree with $p$ in every bit off
the pair, including the $R$-bit. Since their signs agree
and $\delta(q)$ must be $-1$, we now need $\delta(p)=-1$
as well. Yet the projection must still remove the exceptional
class $Uu^2$, so we require $\delta(U)=1$.

Both conditions can be met because $\omega(U)\ge2$. We choose
a new prime $R\nmid NU$, $R\equiv3\bmod4$, as above, prescribing
$\delta=(\cdot/R)$ to be $-1$ at $p$ and at precisely one other
prime of $U$, and $+1$ at the rest.
Thus $\delta(U)=1$.
In \eqref{project} the only retained indices still to check are
$Ju^2$ with $1<J<U$ and $J\mid U$. The ordered graph on $J$
has a vertex $\lambda$ with no outgoing arrow in $J$. Thus
$J/\lambda$ is a square modulo $\lambda$, so $U/J$ and
$U/\lambda$ have the same symbol at $\lambda$.
Lemma~\ref{gain} supplies the extra factor of two. This proves
integrality, and products of two fresh primes still give even
values.

For $n=p^{2j+1}$ we have $J=p$, $t=1$ and $D=U/p$ in
\eqref{prod}, so the symbols match. If $p\equiv1\bmod4$, its
vertex is isolated and $(\frac{U/p}{p})=1$. If $p\equiv3\bmod4$,
no further condition is needed. In both cases Lemma~\ref{gain}
supplies three powers of two. Since $U/p>1$, the factor $\va(U/p)$
supplies at least $\mu+\omega(U)-1$ more. After division in
\eqref{project}, $H[p^{2j+1}]$ is therefore even.

We can now realize the removed vertex by a prime $q$ with
$\delta(q)=-1$, imposing this additional condition modulo $R$.
Off the mutual pair its list agrees with that of $p$. Indeed,
the sign-zero vertices are isolated, and in the sign-one case
the two vertices are consecutive in the ordering. Reciprocity
gives equality of the $R$-bits since $\delta(q)=\delta(p)$ and
the signs agree.
The second part of Lemma~\ref{prime} gives $A(Uq)\equiv H[q]\equiv0\pmod2$, as required.
\end{proof}

With Proposition~\ref{graph} proved, only the distribution lemma
of Section~\ref{distribution} is needed to turn \eqref{early}
into a positive lower density. We next refine the two estimates
in \eqref{bridge} to obtain the constants in Theorem~\ref{whole}.

\section{Counting the arrows}\label{edges}

In Section~\ref{basic} we used only a highest-degree coefficient
to show that the polynomial in the root signs was nonzero. Passing
from this fact to a count of sign choices cost a factor $2^{-3}$
in \eqref{early}. We avoid this loss by evaluating the polynomial
at the prescribed signs. The assignment $x^*$ may now depend on
the signs, since in \eqref{bridge} we condition on both the signs
and the arrows before varying the marks.

\begin{proposition}\label{edge}
Let $A$ satisfy the hypotheses at the start of Section~\ref{basic}.
Uniformly for sign patterns with $\sum_i s_i=\sigma$ and at least
$n/10$ occurrences of each sign, there is an assignment $x^*$ for which
\[
                        \Pr_w(A(s,w,x^*)=1)\ge\kappa-o(1).
\]
\end{proposition}

\subsection{Two kernel estimates}
The evaluation will involve both the determinant of $Q$ and
its adjugate. We therefore need estimates for invertibility and
for corank at most one. Gorokhovsky and Liu
\cite[Corollary~3.14]{GL} give a quantitative estimate for each
fixed corank. For our purposes a short count of subspaces suffices
and requires only that $\rk J\to\infty$ in \eqref{J}.

\begin{lemma}\label{rank}
Fix an alternating $m\times m$ matrix $J$ over $\F$ and choose
$Q$ uniformly subject to $Q+Q^\tp=J$. As $\lambda=\rk J\to\infty$,
\[
 \Pr(\det Q=1)=\kappa+o(1),\qquad
 \Pr(\dim\ker Q\le1)\ge 5/6-o(1).
\]
The probability of a common nonzero vector in the left and right
kernels is at most $2^{-\lambda}$.
\end{lemma}
\begin{proof}
Any vector in both kernels belongs to $\ker J$. For each
nonzero $x\in\ker J$, the uniformity of $Qx$ proved in
Section~\ref{basic} gives $\Pr(Qx=0)=2^{-m}$. Summing over the
$2^{m-\lambda}-1$ possible vectors gives the last assertion.

Let $Z_j$ count the $j$-dimensional subspaces of $\ker Q$.
A fixed $j$-space can lie in this kernel only if $J$ vanishes on
pairs of its vectors. When this holds the probability is
$2^{-mj+\binom j2}$. Indeed, a change of basis by congruence
takes this subspace to the first $j$ coordinates and preserves
uniformity for the transformed alternating part. Setting the first
$j$ columns to zero fixes exactly $mj-\binom j2$ free bits.

Write $g_j=|\mathrm{GL}_j(\F)|=2^{j^2}\prod_{a=1}^j(1-2^{-a})$.
For independent uniform draws in $\F^m$, let $p_i$ be the probability
that the first $i$ are pairwise orthogonal for $J$ and independent
modulo $\ker J$. Then $p_0=1$ and
\[
 p_{i+1}=2^{-i}p_i+O(2^{i-\lambda}).
\]
Indeed, under these conditions orthogonality imposes $i$ independent
equations on the next draw, and its image lies in the previous
span with probability $2^{i-\lambda}$. For fixed $j$, the probability
of dependence modulo $\ker J$ is at most $(2^j-1)2^{-\lambda}$.
Thus the number of pairwise orthogonal ordered tuples independent
in $\F^m$ is $2^{mj}(2^{-\binom j2}+O_j(2^{-\lambda}))$.
Each subspace has $g_j$ ordered bases, and each of the subspaces
counted lies in $\ker Q$ with probability $2^{-mj+\binom j2}$.
The asymptotic count and its elementary upper bound $2^{mj}$
therefore give, respectively,
\[
       \mathbb E Z_j\longrightarrow 1/g_j,\qquad
       \mathbb E Z_j\le 2^{\binom j2}/g_j .
\]
In particular $\Pr(\dim\ker Q\ge2)\le\mathbb E Z_2=1/6+o(1)$.

To compute the probability of invertibility, we use the identity
\[
              \mathbf1_{\ker Q=0}=\sum_{j\ge0}(-1)^j2^{\binom j2}Z_j .
\]
For the zero kernel only $Z_0$ contributes. Otherwise fix a
nonzero $v\in\ker Q$ and group the subspaces $W$ of $\ker Q$
according to $W+\langle v\rangle$. If this sum has dimension $j$,
the group consists of the whole $j$-space and the $2^{j-1}$
complements of $\langle v\rangle$ in it. Their weights cancel.
The expectation of the absolute value of the $j$-th term is bounded
by $2^{j(j-1)}/g_j\le2^{-j}/\kappa$.
We may therefore take expectations and pass to the limit term by
term. For an unrestricted uniform matrix the same limits $1/g_j$
follow by counting independent tuples, each killed with probability
$2^{-mj}$.
The limit is consequently the ordinary invertibility probability
$\lim_m\prod_{j=1}^m(1-2^{-j})=\kappa$.
\end{proof}

\subsection{The lower-degree terms}
To use the assignment $x^*$ of Section~\ref{basic}, we need
$\ell$ vertices carrying the original root signs. Such vertices
exist for large $n$ since each sign occurs at least $n/10$ times
in Proposition~\ref{edge}. On the roots alone, \eqref{totals} gives $\sum_a t_a=\sigma$
whenever $\Phi(t)=1$. We therefore set
\[
 \phi(t_1,\ldots,t_{\ell-1})
 =\Phi\left(t_1,\ldots,t_{\ell-1},\sigma+\sum_{a<\ell}t_a\right).
\]
The multilinear representative of $\phi$ has degree at most
two. For $\ell\le3$ there are at most two variables. Otherwise
$\Phi$ depends only on the sign sums within at most three groups
of equal marks, and one sum is determined by the other two.
At the chosen root signs $\phi=1$. On the full graph the last
root sign is $\sigma+\sum_{a<\ell}t_a+\sum_{i\in O}u_i$.
The last sum vanishes for our initial choice by \eqref{totals},
but it may change under contraction.

Put $z_a=(w_{ia})_{i\in O}$ for $a\le\ell$. Since $\sum_a z_a=Q\mathbf1$,
once the off-diagonal entries of $Q$ are fixed, replacing $z_\ell$
by the diagonal of $Q$ is a bijective change of variables. Thus
$z_1,\ldots,z_{\ell-1}$ are uniform and independent of one another
and of $Q$. By \eqref{J},
$\rk J\ge\rk\diag(u)-1\ge n/10-\ell-1$. Write
\[
 \Delta=\det Q,\qquad C=\adj Q,\qquad L=u^\tp C,\qquad K=C+C^\tp .
\]

\begin{lemma}\label{lowerterms}
For any signs of total $\sigma$, the value $A(s,w,x^*)$ is obtained
from $\phi$ by extending the following substitutions linearly.
\begin{equation}\label{minors}
 \begin{aligned}
  1&\longmapsto\Delta,\\
  t_a&\longmapsto\Delta t_a+Lz_a,\\
  t_at_b&\longmapsto\Delta t_at_b+t_aLz_b+t_bLz_a+z_a^\tp K z_b
                  \qquad(a<b<\ell).
 \end{aligned}
\end{equation}
\end{lemma}
\begin{proof}
To see how the expressions in \eqref{minors} behave under
mergers, we write them as minors. Let $H$ be the matrix defined
by \eqref{Q} on all vertices, with an extra row $*$ listing
their signs. Write
$D_{ab}=\det H[O\cup\{a\},O\cup\{b\}]$ for a root column $b$ and
a root or sign row $a$. The right sides in \eqref{minors} are
$\Delta$, $D_{*a}$ and $D_{ab}+D_{ba}$, respectively.
This follows by expanding the minors using the row from root $a$
to $O$, namely
$z_a^\tp+t_a u^\tp$, and the identity $w_{ab}+w_{ba}=t_at_b$.
When $O$ is empty these are $1,t_a,t_at_b$.

As in Lemma~\ref{leading}, we compare each minor before and after
a flip of $i,j$ with $i\in O$. In both matrices we add row $i$ to
row $j$ whenever row $j$ occurs, and likewise for columns. The
matrices now differ only at $(i,i)$, so the change in determinant
is the minor obtained by deleting row and column $i$. This is the
corresponding minor on the contracted graph, since the column
addition also adds the signs when row $*$ occurs.
Flips between roots cancel in $D_{ab}+D_{ba}$.
Every minor vanishes when a vertex in $O$ has no outgoing arrow.
Thus both sides satisfy the same recursion. Indeed, fixing
$i\in O$, we can remove its outgoing arrows one at a time by
flips. By (M) the change in $A$ is its value on the contracted graph,
and the same holds for the expression in minors. After
the last flip, (Z) and the zero row at $i$ give zero on both
sides. This proves the identity by induction on $|O|$, simultaneously
for all sign patterns of total $\sigma$, since a merger preserves
that total.
\end{proof}

\begin{proof}[Proof of Proposition~\ref{edge}]
If $\phi$ is affine, Lemma~\ref{lowerterms} at the chosen signs gives
$\Delta+u^\tp C z=\det(Q+zu^\tp)$ for a fixed linear combination
$z$ of the free columns, possibly zero. Conditional on $z$, the
matrix $Q+zu^\tp$ is uniform with alternating part
$J+zu^\tp+uz^\tp$, of rank at least
$\rk J-2$, so Lemma~\ref{rank} gives the
desired probability $\kappa+o(1)$.

If $\phi$ is quadratic, choose a monomial $t_at_b$ occurring in
it. Fix $Q$ with $K\ne0$ and take $i,j$ with $K_{ij}=K_{ji}=1$.
We condition on all column bits except the entries of $z_a,z_b$
in rows $i,j$. Denote the two remaining pairs by $x$ and $y$,
respectively. By \eqref{minors} the resulting polynomial has
the form
\[
              x_1y_2+x_2y_1+\text{an affine function}.
\]
The coefficients of $x_1$ and $x_2$ are $y_2$ and $y_1$ plus
fixed constants, so exactly one choice of $y$ makes both vanish.
For each of the other three choices, the polynomial is a nonconstant
affine function of $x$ and takes the value one twice. The conditional
probability of success is therefore at least $(3/4)(1/2)=3/8$.

It remains to bound $\Pr(K\ne0)$. When $Q$ is invertible its
inverse is not symmetric since $J\ne0$. In corank one, $C$ has
rank one, and symmetry of $C$ would give a nonzero common kernel
vector since $QC=CQ=0$. Thus Lemma~\ref{rank} gives
$\Pr(K\ne0)\ge5/6-o(1)$. The resulting lower bound is
$5/16-o(1)$, which suffices since $\kappa<5/16$ by the first
five factors of its product.
\end{proof}

\section{Counting the marks}\label{marks}

\begin{proposition}\label{support}
Let $A$ satisfy the hypotheses at the start of Section~\ref{basic}.
Fix the signs and arrows. If $A$ is nonzero as a function of the
marks, then for uniform independent marks
\[
               \Pr_x(A=1)\ge\beta_N,\qquad
               \beta_6=3/512,\qquad \beta_2=1/16 .
\]
\end{proposition}

For $N=2$ the degree bound of Lemma~\ref{degree} already
gives $2^{-4}=1/16$. For the rest of this section take $N=6$
and fix signs and arrows for which $A$ is nonzero in the marks. To improve
$1/1024$ in \eqref{bridge} by a factor of six, we keep the two
bits of each mark together. This reduces the count to one
multilinear form on six vectors.

\subsection{Selecting a coefficient}
Recall that $x_i=(X_i,Y_i)$. A monomial can use neither bit
at position $i$, one of the two bits, or both. We call the last
two possibilities single and mixed, respectively. We group monomials
with the same set $K$ of mixed positions and the same set $R$ of
single positions. Such a group contributes
\begin{equation}\label{pattern}
                  X_KY_K\,B((x_i)_{i\in R}),
\end{equation}
where $B$ is linear in each argument. For example,
$X_1Y_1(X_2Y_3+Y_2X_3)$ has $K=\{1\}$ and $R=\{2,3\}$,
and $B(x_2,x_3)$ is the determinant of the two marks.

We select a nonzero group by maximizing $t=|K|$ and, subject
to this, $r=|R|$.
In this section $r$ always denotes this number of single positions.
Write $\wt(B)$ for the number of tuples at which $B$ is one.

\begin{lemma}\label{selectB}
For the group selected in \eqref{pattern} we have $1\le t\le2$,
and $B$ vanishes whenever $6-t$ arguments are equal. Moreover,
\begin{equation}\label{supportbound}
                    \Pr_x(A=1)\ge \wt(B)/4^{t+r}.
\end{equation}
\end{lemma}
\begin{proof}
For fixed marks outside $K\cup R$, summing $A$ modulo two over
the marks on $K$ extracts the coefficient of $X_KY_K$. By
maximality of $t$ the resulting function is affine in each mark
on $R$, and by maximality of $r$ the terms involving every mark
on $R$ give exactly $B$. To isolate these terms, we discard,
one argument at a time, all terms missing that argument. This
cannot increase the weight. With the other arguments fixed,
a nonconstant affine function still takes the value one twice,
while a constant becomes zero. Thus the sum over $K$ takes the
value one at least $\wt(B)$ times as the marks on $R$ vary.
Each such value requires at least one choice of marks on $K$
with $A=1$, proving \eqref{supportbound}.

By Lemma~\ref{degree}, $t\le2$. To see that $t\ge1$, take
an input at which $A=1$ and fix every mark except $x_k$.
By \eqref{totals}, the only possible nonzero value of $A$ occurs at
$x_k=c_*+\sum_{i\ne k}x_i$, the value at the chosen input.
Thus the sum over $x_k$ is one. This sum extracts
the coefficient of the product of its two bits, so a mixed
position occurs.

It remains to consider $6-t$ equal arguments of $B$. When
the common value is zero, multilinearity gives the result.
Otherwise we take the common value as the first basis vector.
Under a change of basis $X_iY_i$ becomes $X_iY_i$ plus linear
terms. By maximality of $t$ the selected group therefore transforms
by the same basis change on the arguments of $B$. A surviving term
would have degree at least six in the first coordinate, contrary
to Lemma~\ref{degree}.
\end{proof}

Since $B$ has degree $r$ in $2r$ bits, $\wt(B)\ge2^r$.
For $2t+r\le7$, \eqref{supportbound} already gives
$2^{-7}>3/512$. We may therefore suppose
\[
                 8\le 2t+r\le10,
\]
where the upper bound follows from Lemma~\ref{degree}.
Thus $6\le r\le8$ for $t=1$, and $4\le r\le6$ for $t=2$.

\subsection{A six-linear form}
For $x_i=(u_i,v_i)$ define
\begin{equation}\label{Tformula}
 T(x_1,\ldots,x_6)=[z^3]\prod_{i=1}^6(u_i+v_i z).
\end{equation}
Thus $T$ is symmetric and multilinear. On basis tuples it is one
precisely when each basis vector occurs three times.
To see that this description is independent of the basis,
it suffices to check the two generators of $\mathrm{GL}_2(\F)$.
Interchanging the basis vectors preserves it, and replacing $e_2$
by $e_1+e_2$ in a tuple with $j$ copies of $e_2$ gives
$\binom j3\bmod2$, equal to one exactly at $j=3$ for $0\le j\le6$.

Any nonzero vector can be chosen as a basis vector, so
multilinearity shows that four equal arguments force zero.
For nonzero entries the remaining
multiplicity patterns of the three nonzero vectors are $(3,3,0)$,
$(3,2,1)$ and $(2,2,2)$, up to order. Expanding the entries equal
to $e_1+e_2$ gives one in the first two cases and zero in the last.
Consequently
\begin{equation}\label{Tcount}
 \wt(T)=3\binom63+6\frac{6!}{3!\,2!}=420,\qquad
 T(x_1,\ldots,x_6)=1\ \Longrightarrow\ \sum_i x_i\ne0.
\end{equation}

\begin{lemma}\label{singlemixed}
If $t=1$ and $2t+r\ge8$, then $r=6$ and $B=T$.
\end{lemma}
\begin{proof}
We first show that $B$ is symmetric. Suppose $K=\{k\}$.
The function $G=\sum_{x_k}A$ is affine in each remaining mark.
For any two distinct remaining positions $i,j$,
\[
    \sum_{y\in\F^2}G(\ldots,x_i+y,\ldots,x_j+y,\ldots)=0.
\]
Indeed the total mark determines $x_k$, unchanged by the simultaneous
translation. With that $x_k$ fixed, the sum equals the sum of $A$
over $x_i,x_j$, since only pairs with the prescribed sum can
contribute. It is zero because no term has two mixed positions.
Summation over $y$ extracts the coefficient of $y_1y_2$, since
the other three multilinear monomials sum to zero. As $G$ is
affine in each mark, this coefficient is
$[X_iY_j]G+[Y_iX_j]G$, a polynomial in the other marks.
Thus every transposition of two slots of $B$ fixes $B$.

Here $r\ge6$, and Lemma~\ref{selectB} shows that five equal
arguments force zero. We show that four suffice. With $r-6$ arguments fixed,
we use exponents to denote repetitions in the six free slots. For any basis $x,y$,
\[
                     0=B((x+y)^5,x)=B(y^4,x^2).
\]
In the binomial expansion the number of copies of $y$ must be
$0,1,4$ or $5$ for the coefficient to be odd. The cases $0,1,5$
each give at least five equal arguments, leaving only the term
displayed. Thus, with four copies of $y$ fixed, the pair $(x,x)$
gives zero, and so does any basis pair containing $y$.
Multilinearity proves the assertion for arbitrary pairs.
For $r>6$ every basis tuple would contain four equal entries.
Thus $r=6$. By symmetry all basis tuples with three entries of
each kind have the same value, necessarily one since $B\ne0$.
\end{proof}

\subsection{Two mixed positions}
When two positions are mixed, the argument by simultaneous
translation no longer forces symmetry. We can nevertheless
express the remaining coefficients in terms of the same $T$.
Relabel the single positions as $1,\ldots,r$.

\begin{lemma}\label{twomixed}
For $t=2$ and $4\le r\le6$, the form $B$ in \eqref{pattern}
belongs to the $\F$-span of the functions
\begin{equation}\label{extension}
                   T(x_1,\ldots,x_r,y_{r+1},\ldots,y_6),
\end{equation}
where the extra arguments are basis vectors or repetitions of
distinct $x_i$. The assertion holds without the maximality
assumption on $r$.
\end{lemma}
\begin{proof}
We argue by induction on the number of vertices. By (M) the
change in $B$ under a flip is obtained from the contracted graph
by substituting $x_i+x_j$ for the merged mark. If both $i,j$
belong to $K\cup R$, the only way to supply both positions is
to split a mixed factor into two singles. The two mixed factors
on $K$ would then also be needed, contradicting
Lemma~\ref{degree}. Thus such flips do not change $B$.
For every other flip the change is a coefficient of the same
type on a smaller graph, hence lies in the span of
\eqref{extension} by induction. This is why we allow $r$ to be
nonmaximal.

It remains to check one choice of arrows. If a position is
unused, we choose all its outgoing bits to be zero. Extracting
the coefficient sets its mark to zero as well, so (Z) gives
$B=0$. If every position is used, we take an ordered graph,
placing the two mixed positions consecutively if both have
sign one.

Write $\mathsf Z(x)$ for an isolated sign-zero vertex and
$\mathsf S(x)$ for an entry of the sign-one list. A word denotes
the value of $A$ on the resulting graph. A sum in any position
is expanded by linearity. Each of the following identities
holds with the same surrounding letters on the two sides.
The letters $\mathsf Z(x)$ commute with all letters,
$\mathsf Z(0)=0$ by (Z), and adjacent interchange gives
\[
                \mathsf S(x)\mathsf S(y)+\mathsf S(y)\mathsf S(x)=\mathsf Z(x+y)
\]
by (M). In fact the two vertices have the same arrows to
every other vertex, so their merger is isolated.
A mixed position contributes $H=\sum_x \mathsf Z(x)$ or
$R_0=\sum_x \mathsf S(x)$, since we sum over all four choices of
that mark. If the two signs agree, the pairing argument in
Lemma~\ref{degree} gives zero. Otherwise both $H$ and $R_0$
occur. For the single positions put
\[
       P=\mathsf S(0)+\mathsf S(e_1),\qquad Q=\mathsf S(0)+\mathsf S(e_2).
\]
Interchanging adjacent letters gives
\[
 PQ+QP=H,\qquad PR_0+R_0P=QR_0+R_0Q=0 .
\]
In the first sum the four mergers give the four summands of
$H$. In each of the other sums every summand occurs twice.
Thus $R_0$ commutes with $P,Q$. In a word containing $H,R_0$
we may also commute $P,Q$. In the extra term $H^2R_0$, interchanging
the two isolated vertices pairs the terms with distinct marks, and (R)
kills those with equal marks.

For any surrounding words $U,V$, the values satisfy
\[
 UHR_0P^2V=UHR_0\mathsf Z(e_1)V,\qquad
 UHR_0Q^2V=UHR_0\mathsf Z(e_2)V.
\]
Indeed, in each square the two diagonal terms vanish by (R), and (M)
merges the two off-diagonal terms. Applying these reductions twice gives
\[
 HR_0P^4=HR_0\mathsf Z(e_1)^2=0,\qquad
 HR_0Q^4=HR_0\mathsf Z(e_2)^2=0 .
\]
Keeping the surrounding letters is essential, since (R)
requires at least three vertices.

At a sign-one single position, extracting the $X_i$ coefficient
gives $\mathsf S(0)+\mathsf S(e_1)=P$, and extracting the $Y_i$
coefficient gives $Q$. Evaluation at $x_i=(u_i,v_i)$ therefore
supplies $u_iP+v_iQ$. A sign-zero single supplies
$u_i\mathsf Z(e_1)+v_i\mathsf Z(e_2)$.
This is the square of $u_iP+v_iQ$ inside our word, since
$u_i^2=u_i$, $v_i^2=v_i$ and the cross term $u_iv_iH$ is killed
by the existing $H$.

We can therefore expand the product of these linear factors in
commuting indeterminates $P,Q$. Each $x_i$ occurs once or twice in the
list of factors. The coefficient of $P^aQ^b$ is weighted by
the value of the word $HR_0P^aQ^b$, so only $a,b\le3$ matter.
For $a+b$ equal to the length of the list, append $3-a$ copies
of $e_1$ and $3-b$ copies of $e_2$. Formula \eqref{Tformula}
then reads precisely this coefficient, since the appended
factors multiply the polynomial in $z$ by $z^{3-b}$.
This proves \eqref{extension}.
\end{proof}

\begin{samepage}
For example, consider an ordered graph with one mixed position
of each sign and four single positions of signs $0,1,1,1$,
respectively. We evaluate the coefficient form at
$(x_1,x_2,x_3,x_4)=(e_1+e_2,e_1,e_1,e_2)$.
The first argument supplies $(P+Q)^2$ since its sign is zero.
In the presence of $HR_0$ we get
\[
             (P+Q)^2P^2Q=(P^2+Q^2)P^2Q=P^2Q^3.
\]
To read the coefficient of $P^2Q^3$, repeat $x_1$ and append
$e_1$. Indeed
\[
 T(x_1,x_1,x_2,x_3,x_4,e_1)=[z^3](1+z)^2z=1.
\]
Appending $e_2$ instead gives $[z^3](1+z)^2z^2=0$.
Thus $HR_0P^2Q^3$ is the only word left to evaluate. Its
coefficient is one, but the word itself may still have value zero.
\end{samepage}

\subsection{The three weights}
\begin{proof}[Proof of Proposition~\ref{support}]
By Lemmas~\ref{singlemixed} and~\ref{twomixed}, the remaining
cases have $r=4,5,6$. For $r=6$ we have $B=T$ since $B\ne0$,
so $\wt(B)=420$.

For $r=5$ we must have $t=2$. By linearity in the last
argument of \eqref{extension},
\[
            B=T\Big(x_1,\ldots,x_5,y+\sum_{i\in I}x_i\Big)
\]
for some $y\in\F^2$ and $I\subseteq\{1,\ldots,5\}$.
Replacing $I$ by its complement adds
$T(x_1,\ldots,x_5,\sum_{i=1}^5 x_i)=0$ by \eqref{Tcount}.
Hence we may take $|I|$ even.

Put $j=|I|+1$. Let $C_j(y)$ count the six-tuples with $T=1$
whose entries in $j$ specified positions sum to $y$. Taking
these positions to be $I\cup\{6\}$ gives $\wt(B)=C_j(y)$,
as the first five entries determine the sixth.

Since $T$ vanishes if any argument is zero, $C_1(0)=0$.
For $j=3$ a zero sum requires the three distinct nonzero
vectors in one of six orders. The other three entries have
multiplicities $2,1,0$ in some order. Three equal
entries would give four copies in all, and three distinct ones
would give the excluded pattern $(2,2,2)$. There are six choices
of the repeated and single vectors and three positions for the
singleton. Thus $C_3(0)=6\cdot6\cdot3=108$.
For $j=5$ a zero sum forces the three multiplicities to have
the same parity. Thus they are $3,1,1$, and the remaining entry
repeats a singleton, giving $C_5(0)=3\cdot20\cdot2=120$.
Since $T$ is invariant under change of basis, the three
nonzero sums occur equally often. The counts are therefore
\[
\begin{array}{c|rrr}
 j&1&3&5\\ \hline
 C_j(0)&0&108&120\\
 C_j(y)\quad(y\ne0)&140&104&100
\end{array}
\]
Indeed, the second row is $(420-C_j(0))/3$. Since $B\ne0$,
its weight is at least $100$.

For $r=4$ we claim that $\wt(B)\ge24$. If in one position
all three nonzero inputs give nonzero trilinear forms, each of
these has weight at least $2^3$ by the degree bound, giving
$3\cdot2^3=24$. Otherwise each slot has a nonzero vector on
which $B$ vanishes identically in the other arguments. Taking
such a vector as the first basis vector in each slot leaves
only one possible nonzero basis value. Thus $B$ would be a
product of four linear forms.

To rule out this factorization, let $\tau_{ij}$ interchange
arguments $i,j$. For every partition into pairs $\{i,j\}$
and $\{k,l\}$, \eqref{extension} gives
\[
                     (1+\tau_{ij})(1+\tau_{kl})B=0 .
\]
By symmetry of $T$, a term can contribute only if the last
two slots repeat one argument from each pair. Its contribution
is then
\[
                 T(x_1,\ldots,x_4,x_i+x_j,x_k+x_l)=0
\]
by \eqref{Tcount}, since the six arguments sum to zero.

By Lemma~\ref{selectB}, $B(x,x,x,x)=0$ for every $x$.
In a product of four linear forms the kernels would therefore
cover $\F^2$, so all three nonzero forms would occur.
One of the forms would occur twice, so we could pair each copy
with a different form. For distinct nonzero linear forms
$\alpha,\beta$, the expression
$\alpha(x)\beta(y)+\alpha(y)\beta(x)$ is one at $(e_1,e_2)$.
Using this input for both pairs would make the double
difference one, a contradiction.

Finally $t\le2$, so \eqref{supportbound} gives
\[
 \Pr_x(A=1)\ \ge\
 \min\left\{\frac{24}{4^6},\frac{100}{4^7},\frac{420}{4^8}\right\}
 =\frac{3}{512}.
\]
\end{proof}

\begin{proof}[Proof of Proposition~\ref{liftcount}]
With probability $1/2-o(1)$ the signs sum to $\sigma$ and
each occurs at least $n/10$ times. Given these signs, the
arrows admit a successful choice of marks with probability at
least $\kappa-o(1)$ by Proposition~\ref{edge}. For each such
outcome, Proposition~\ref{support} gives a fraction $\beta_N$
or more of successful marks. Thus $\Pr(A=1)\ge\beta_N\kappa/2-o(1)$.
As explained in Section~\ref{series}, Lemma~\ref{transfer}
converts this probability bound into a lower density by multiplying
by the density $\delta_N$ of squarefree integers coprime to $N$.
Thus
\[
 \rho_6=\frac3{\pi^2}\frac{\kappa}{2}\frac3{512}
       =\frac{9\kappa}{1024\pi^2},\qquad
 \rho_2=\frac4{\pi^2}\frac{\kappa}{2}\frac1{16}
       =\frac{\kappa}{8\pi^2}.
\]
In fact, for each function $A$ furnished by Proposition~\ref{graph},
we have proved
\begin{equation}\label{commonE}
 E_A:=\{D>1:D\text{ squarefree},\ (D,N)=1,\ A(D)=1\}
     \subseteq\sfD_N(b),\qquad \underline\delta(E_A)\ge\rho_N .
\end{equation}
The error is uniform since only finitely many tests occur
by Lemma~\ref{finite}. Combining \eqref{commonE} with
\eqref{eq:project} and \eqref{totals} gives \eqref{eq:liftcount}.
Specializing to $r\equiv d\bmod24$ in
\eqref{master} gives \eqref{uniform} and hence \eqref{eq:main}.
\end{proof}

\section{Averaging the residue symbols}\label{distribution}

We prove Lemma~\ref{transfer}. The symbols involving the smallest
prime factors need not be uniformly distributed. We first show that
prescribing any fixed number of initial columns changes the probability
of a symmetric event by $o(1)$. For the other columns we can use
cancellation in the sum over a single prime. By encoding each subset in the
Fourier expansion as a divisor, we can estimate the contribution
of all subsets at once.

\begin{proof}[Proof of Lemma~\ref{transfer}]
Order the prime factors of $D$ as $p_1<\cdots<p_n$.
Column $j$ records $p_j\bmod v$ and $(p_i/p_j)$ for $i<j$.
These data determine the graph by reciprocity. In the random model
the columns are independent. For each $n$ let $h_j$ denote the
probability of $\mathcal E_n$ after the first $j$ columns have been
specified and the rest filled in at random. Thus $h_0=P_n$ and
$h_n=\ind_{\mathcal E_n}$. We evaluate the $h_j$ at the columns
of the integer $D$.

Fix $K\ge1$ and a pattern on $K$ vertices. For $n\ge K$ choose
$\lfloor n/K\rfloor$ disjoint ordered $K$-tuples of vertices.
Since the pattern on each tuple depends only on its own residue
classes and pair symbols, the indicators of its occurrence in the
random model are independent with common mean
\[
                 b_K=\varphi(v)^{-K}2^{-\binom K2}.
\]
Indeed the law is invariant under permutations, since reversing
the choice of the free bit of a pair merely translates it by a
constant once the signs are given. Let $Z$ be the average of the indicators. By symmetry,
conditioning on an occurrence in any one tuple gives the same
probability $h_K$ for $\mathcal E_n$. Averaging over the tuples and
applying Cauchy's inequality with
$\operatorname{Var}(Z)\le b_K/\lfloor n/K\rfloor$ gives
\[
 b_K(h_K-P_n)=\EE\big[\ind_{\mathcal E_n}(Z-b_K)\big],
 \qquad |h_K-P_n|\le \big(b_K\lfloor n/K\rfloor\big)^{-1/2}.
\]
The bound tends to zero uniformly in the pattern as $n\to\infty$.
For fixed $B$ the integers with $\omega(D)\le B$ have density zero.
Indeed, counting only prime divisors $p\le z$ gives an upper
bound for $2^{-\omega(D)}$. The conditions $p\mid D$ are independent
modulo the product of these primes by the Chinese remainder theorem,
so the upper mean is at most $\prod_{p\le z}(1-1/(2p))$. This tends
to zero since $\sum_p 1/p$ diverges, whereas $2^{-\omega(D)}\ge
2^{-B}$ on the set in question. It follows
that the total contribution of $h_{\min(n,K)}-P_n$ to
\eqref{eq:transfer} is $o_K(X)$.

It remains to sum $h_j-h_{j-1}$ for $K<j\le n$. We may restrict
column $j$ to $q=p_j>Y_j=\exp(\exp(j/5))$ at a cost
$O(X(e/5)^j)$. In fact, the discarded integers have at least $j$
prime divisors at most $Y_j$, so their number is at most
\[
 \frac{X}{j!}\left(\sum_{p\le Y_j}\frac1p\right)^j
 \ll X(e/5)^j
\]
by Mertens' estimate \cite{DavenportMNT}. We discard only the
$j$-th difference, whose absolute value is at most one.

For fixed $n$ and preceding columns, averaging $h_j$ over column
$j$ gives $h_{j-1}$. Thus the constant term in the Fourier
expansion of $h_j-h_{j-1}$ vanishes. The characters of $(\Z/v\Z)^\times$ and the products
of the symbols $(p_i/p_j)$ give the remaining terms
\begin{equation}\label{fourier}
 \sum_{\chi,S}^{*}\alpha_{\chi,S}\chi(q)\sym{d_S}{q},\qquad
 S\subseteq\{1,\ldots,j-1\},\qquad d_S=\prod_{i\in S}p_i .
\end{equation}
The star omits the principal character paired with the empty set.
Every coefficient has absolute value at most one.

Group the terms by the value $\delta=d_S$ and write $D=m\delta q$.
For fixed $m,\delta,j$, list the prime divisors of $m\delta$ as
$r_1<\cdots<r_t$ and put $r_{t+1}=\infty$. We require $m\delta$ to be
squarefree and prime to $N$, $t\ge j-1$, and $\delta\mid r_1\cdots r_{j-1}$.
The first $j-1$ primes $r_i$ determine the preceding columns. Moreover, $n=t+1$ and $S=\{i:r_i\mid\delta\}$. Thus $\alpha_{\chi,S}$ is
fixed as $q$ varies over the primes satisfying
\[
               r_{j-1}<q<r_j,\qquad Y_j<q\le X/(m\delta).
\]
Each admissible pair $m,\delta$ recovers its subset $S$.

Restrict $\delta$ and $q$ to $[D_0,2D_0)$ and $[Q,2Q)$, respectively,
with $D_0,Q$ powers of two. Put $H=\log Q$. Since $2Q>Y_j$,
we have $2^j\ll H^4$. For fixed $m,\chi$ let $I_\delta$ be the interval
cut out by the conditions on $q$ inside $[Q,2Q)$. We show that
\begin{equation}\label{block}
 \left|\sum_\delta\alpha_{m,\delta,\chi}
             \sum_{q\in I_\delta\ {\rm prime}}\chi(q)\sym{\delta}{q}\right|
              \ll D_0 Q H^{-20},
\end{equation}
where the star restriction in \eqref{fourier} is understood.
Throughout we may take $K$ sufficiently large.

For $D_0\le H^{400}$ the inner sum involves a nonprincipal
character modulo $v\delta$. Indeed $4\mid v$, and each prime dividing
$\delta>1$ contributes a nontrivial local character by reciprocity.
When $\delta=1$ the claim follows from the star restriction.
Since $v\delta\le H^{402}$, the Siegel--Walfisz theorem in character
form \cite[Ch.~22]{DavenportMNT}, applied at both endpoints,
gives $O(QH^{-25})$ for each inner sum.

For larger $D_0$ we first record an elementary bilinear bound.
Suppose $1\le R\le S_0$, and let $a\in[R,2R)$ and $b\in[S_0,2S_0)$
range over odd squarefree integers with at most $j$ prime factors.
For any weights of absolute value at most one,
\begin{equation}\label{bilinear}
 \left|\sum_{a,b}\alpha_a\beta_b\sym ba\right|
                \ll 2^j R S_0 R^{-1/8}.
\end{equation}
H\"older's inequality bounds the fourth power of the left side by
\[
             O\left(R^3\sum_a\left|\sum_b\beta_b\sym ba\right|^4\right).
\]
In the expansion of the fourth power we group terms with the
same product $u=b_1b_2b_3b_4$. Since $u$ has at most $4j$ prime
factors counted with multiplicity, assigning each occurrence to one
of the four factors gives at most $4^{4j}$ ordered factorizations.
The collected coefficients have sum of absolute values $O(S_0^4)$
and sum of squares of absolute values $O(4^{4j}S_0^4)$.
Cauchy's inequality now bounds the fourth power by
\[
 \ll R^3 4^{2j}S_0^2
 \left(\sum_{u\le16 S_0^4}\left|\sum_a\sym ua\right|^2\right)^{1/2}
 \ll R^3 4^{2j}S_0^2 (RS_0^4+R^4)^{1/2}.
\]
In the expanded square the diagonal $a=a'$ contributes
$O(RS_0^4)$. For $a\ne a'$ the product of the two characters is
nonprincipal modulo $aa'$, since some prime divides just one of
the squarefree integers $a,a'$. Complete periods cancel, leaving
a sum of absolute value at most $aa'$ for each pair, hence
$O(R^4)$ in all. Since $R\le S_0$, taking fourth roots gives
\eqref{bilinear}. By quadratic reciprocity the same bound holds
with numerator and denominator interchanged, as the sign is
constant on each pair of residue classes modulo four.

To apply \eqref{bilinear} when $D_0>H^{400}$, we must separate
the variables $\delta$ and $q$ in the condition $q\in I_\delta$. We divide
$[Q,2Q)$ into $\lceil H^{20}\rceil$ equal intervals. For each $\delta$
at most two intervals meet $I_\delta$ without lying entirely inside it.
Their total contribution over all $\delta$ is $O(D_0 QH^{-20})$. For a complete
interval, the condition that it lie inside $I_\delta$ can be included
in the weight on $\delta$. The weights now separate, and
\eqref{bilinear} bounds the total from complete intervals by
\[
 \ll H^{20}2^j D_0 Q\min(D_0,Q)^{-1/8}
 \ll D_0 QH^{-26}.
\]
This gives \eqref{block}.

We have $m\le X/(D_0Q)$. For each $Q$ there are $O(jH)$
choices of $D_0$, since $\delta\le(2Q)^{j-1}$. There are at most eight
choices of $\chi$. Let $E(X)$ denote the sum on the left of
\eqref{eq:transfer}. For fixed sufficiently large $K$, the first
$\min(n,K)$ columns contribute $o_K(X)$ in total. Summing
\eqref{block} over the remaining columns and including the cost of
discarding the primes $q\le Y_j$ gives
\[
 \limsup_{X\to\infty}\frac{|E(X)|}{X}
 \ll \sum_{j>K}\left((e/5)^j+
 j\!\!\sum_{\substack{Q=2^a\\2Q>Y_j}}(\log Q)^{-19}\right)
 \ll\sum_{j>K}\big((e/5)^j+j\exp(-18j/5)\big).
\]
The implied constants are independent of $K$. The last tail tends
to zero as $K\to\infty$, proving the lemma.
\end{proof}

\section{Nonvanishing of quadratic twists}\label{twists}

We first identify the quadratic twists whose central values are
detected by the squarefree coefficients of an eigenform in $V_{d,r}$.
We then show that every newform in Theorem~\ref{twmain} arises
from such an eigenform. Throughout this section $d/2=k+1/2$
with $k\ge2$.

\subsection{The discriminants attached to an eigenform}
Let $0\ne G\in V_{d,r}$ be a simultaneous eigenform of the
$T_{p^2}$ for $p\nmid N$. By Corollary~\ref{squarefree} there is
$D_0\in\sfD_N(b)$ with $G[D_0]\ne0$. Define
\[
                       f=\frac{S_{D_0}(G)}{G[D_0]} .
\]
The lift lies in the new subspace of weight $2k$ and level $N$,
and $S_{D_0}(G)[1]=G[D_0]$ gives $f[1]=1$. By \eqref{lift},
$f$ is an eigenform away from $N$. Comparing first coefficients
and evaluating the divisor sum at multiples of $p\mid N$ give,
respectively,
\begin{equation}\label{eig}
 T_{p^2}G=\xi(p)f[p]G\quad (p\nmid N),\qquad
 U_pf=\sym{p}{b}p^{k-1}f\quad (p\mid N).
\end{equation}
Indeed, when $p\mid N$, only divisors containing the full $p$-part
of the index contribute to the sum, since $\xi(p)=0$. Thus
multiplying the index by $p$ introduces the factor
$(p/D_0)p^{k-1}=(p/b)p^{k-1}$, as $D_0\equiv b\bmod 4N$.
$f$ is therefore a normalized newform. The Hecke relations determine
its coefficients from \eqref{eig}, so $f$ depends only on the
joint eigenspace of $G$ and is independent of $D_0$.

Since $r\equiv 2k+1\bmod4$ and $b=r/h$, we have
$b\equiv(-1)^k\bmod4$ if $h=1$, and $b\equiv(-1)^{k+1}\bmod4$
if $h=3$. By \eqref{signsAL} the class $b$ is exactly $b_f$
in \eqref{residue}. Write $\epsilon=\epsilon_f$.

\begin{lemma}\label{central}
For $G$ and $f$ as above and every $D\in\sfD_N(b)$,
\[
             G[D]\ne0
       \quad\Longleftrightarrow\quad
             L(f\otimes\chi_{\epsilon D},k)\ne0 .
\]
\end{lemma}
\begin{proof}
We use Waldspurger's theorem \cite[pp.~376--379, Th\'eor\`eme~1]{Wald}
at level $v^2$ with odd weight parameter $2k+1$ and character
$\psi$. The factor $\xi(p)$ in \eqref{eig} identifies the
integral-weight newform in his notation as $\varphi=f\otimes\xi$.
Here we take the primitive newform with the prescribed eigenvalues
away from the conductors.

We verify Waldspurger's two hypotheses for $\varphi$.
The existence of $G$ implies (H1) by \cite[p.~377, Proposition~2]{Wald}.
For (H2)(a), it suffices to check that the local representation
at two is not supercuspidal. Since $2\mid N$ and $f[2]\ne0$,
the trivial twist of $f$ already meets the criterion in
\cite[p.~384, \S III.A.2, $2^\circ$]{Wald}. Twisting by $\xi$
preserves this local property.

Waldspurger's auxiliary character is $\chi_0=\psi\chi_{-4}^k$.
At level six, $\xi=\psi=\chi_{12}$, whereas at level two
$\psi=1$ and $\xi=\chi_{-4}$. Thus $\xi\chi_0^{-1}$ is
$\chi_{-4}^k$ or $\chi_{-4}^{k+1}$, respectively. This accounts
for the sign $\epsilon$ in \eqref{residue} and gives
\[
        \varphi\otimes\chi_0^{-1}\chi_D
                   =f\otimes\chi_{\epsilon D}.
\]
By part (i) of the theorem, the function $A_\varphi$ on squarefree
integers appearing in his formula satisfies
\begin{equation}\label{waldzero}
        A_\varphi(D)=0
        \quad\Longleftrightarrow\quad
        L(f\otimes\chi_{\epsilon D},k)=0 .
\end{equation}
Indeed, Waldspurger's unitary central point $1/2$ corresponds to $k$ in
our normalization. The archimedean factor and the epsilon factor
in the formula for $A_\varphi(D)^2$ are nonzero.

It remains to check that the local factors in the formula for
$G[D]$ contribute no additional zeros on $\sfD_N(b)$.
By part (ii) of the theorem, $G$ is a linear combination of series
whose coefficient at $D$ is
\[
            A_\varphi(D) D^{(2k-1)/4}\prod_p c_p(D).
\]
The auxiliary levels $E$ satisfy $\widetilde N(\varphi)\mid E\mid v^2$.
For $p\nmid v$, the local factor is the unramified $c_p^0(D)=1$
since $\operatorname{ord}_p D$ is zero or one. At level two
this includes $p=3$ even when $3\mid D$. At $p\mid v$ each
$c_p$ is invariant under multiplication of its argument by the
square of a $p$-adic unit
\cite[pp.~377--378, \S I.3, $2^\circ$--$5^\circ$]{Wald}.
Since $D$ and $D_0$ are in the same reduced class modulo $4N$,
their ratio is $1\bmod8$ and, when $N=6$, also $1\bmod3$.
It is therefore a unit square at every $p\mid v$. Each product
of local factors is constant on $\sfD_N(b)$, so the linear
combination takes the form
\[
        G[D]=c_G A_\varphi(D)D^{(2k-1)/4}
                    \qquad(D\in\sfD_N(b)).
\]
Evaluating at $D_0$ shows that $c_G\ne0$, so the equivalence in
\eqref{waldzero} holds with $G[D]$ in place of $A_\varphi(D)$.
\end{proof}

\subsection{Exhausting the newspace}
The correspondence with prescribed Atkin--Lehner signs is due to
Yang \cite[Theorems~1 and~2]{Yang}. We give the dimension argument
for surjectivity here, so that the same proof handles both levels
and all the small weights.

\begin{proof}[Proof of Theorem~\ref{twmain}]
Fix $N$ and $k$. Let $r$ run through the integers $1\le r<24$
with $r\equiv2k+1\bmod4$ and $(r,24)=6/N$. The classes
$b=r/(6/N)$ run through all reduced classes modulo $4N$ with
$b\equiv\epsilon\bmod4$. The sign patterns in \eqref{signsAL}
are distinct by \eqref{residue}.

For each $r$, the lifts $S_D$ have trivial common kernel by
\eqref{eq:class}. Since $V_{d,r}$ is finite dimensional, finitely
many of the lifts suffice to embed it in a direct sum of newspaces.
By \eqref{lift}, the image is invariant under the operators
$\xi(p)T_p$ for $p\nmid N$. Newform theory \cite{LiNew} gives
simultaneous diagonalizability of these operators and hence a
simultaneous eigenbasis of $V_{d,r}$.

Fix a joint eigenspace $W$ and a nonzero $G_0\in W$. By
Corollary~\ref{squarefree}, choose $D_0\in\sfD_N(b)$ with
$G_0[D_0]\ne0$. For the newform $f$ attached to $G_0$,
Lemma~\ref{central} gives $L(f\otimes\chi_{\epsilon D_0},k)\ne0$.
For any other nonzero $G\in W$, Corollary~\ref{squarefree} supplies
a possibly different $D_G$ with $G[D_G]\ne0$. By \eqref{eig}, the
normalized lift of $G$ at $D_G$ has the same good and bad Hecke
eigenvalues as $f$, so it equals $f$. Applying Lemma~\ref{central}
to $G$ at the original $D_0$ now gives $G[D_0]\ne0$. Evaluation at
$D_0$ is thus injective on $W$, and $\dim W=1$. Distinct eigenspaces for
fixed $r$ give different eigenvalues away from $N$, while distinct
$r$ give different Atkin--Lehner signs. Hence the eigenbasis
vectors across all $r$ give distinct normalized newforms.

To count these newforms, write $m(u)=\dim M_u(1)$ and
$n_N(k)=\dim S_{2k}^{\rm new}(\Gamma_0(N))$. By \eqref{eq:space}
the number just obtained is $\sum_{a\in I_N}m(k-a)$, where
\[
 I_2=\{1,4,7,10\},\qquad I_6=\{0,2,3,5,6,8,9,11\}.
\]
Here $a=(r-1)/2$, and terms with $k<a$ or $k-a$ odd vanish.
The dimension formulas \cite[Propositions~6.1 and~6.4]{Stein}
and the oldform decomposition give
\begin{align*}
 n_2(k)&=\lfloor k/2\rfloor-1-2m(2k-12),\\
 n_6(k)&=2k+1-2\lfloor k/2\rfloor-2\lfloor 2k/3\rfloor+4m(2k-12).
\end{align*}
For even $u\ge0$,
$m(u)=1+\lfloor u/12\rfloor-\ind_{u\equiv2\bmod12}$.
Substitution in both expressions gives the following common
values for $n_N(k)$ and $\sum_{a\in I_N}m(k-a)$.
\[
\begin{array}{c|rrrrrrrrrrrr}
 k&2&3&4&5&6&7&8&9&10&11&12&13\\ \hline
 N=2&0&0&1&1&0&2&1&1&2&2&1&3\\
 N=6&1&1&1&1&3&1&3&3&3&3&5&3
\end{array}
\]
This table suffices for all $k\ge2$. Indeed, replacing $k$ by
$k+12$ increases both expressions by two at level two and by four
at level six. For the initial negative arguments the same
calculation holds because $m(u)=0$ for $u<0$ and $m(u+12)=1$
for $u=-8,-6,-4,-2$. Thus our newforms constitute a basis of the
newspace.

For every $f$ we can now choose the corresponding $G$.
Lemma~\ref{central} identifies the set in \eqref{valcount} with
the set counted in Corollary~\ref{squarefree}, so the lower bound
and its uniform error term carry over unchanged.
\end{proof}

\begin{proof}[Proof of Theorem~\ref{simul}]
For each $f$ we choose the corresponding eigenform $G$ and
apply \eqref{eq:project} to obtain an integral form $F_0$.
Proposition~\ref{graph} supplies a nonzero function $A$ for $F_0$.
If $D\in E_A$, then $A(D)=1$, so the first nonvanishing in the
following chain holds by \eqref{totals}.
\[
 S_D(F_0)\ne0\ \Longrightarrow\ S_D(G)\ne0\
 \Longrightarrow\ G[D]\ne0\
 \Longrightarrow\ L(f\otimes\chi_{\epsilon_f D},k)\ne0 .
\]
The first implication follows from \eqref{eq:project}, the second
from the Hecke recurrence for $G$, and the third from
Lemma~\ref{central}. Thus we use the eigenform property of $G$ only
after passing back from $F_0$, which need not be an eigenform.

Grouping the $f$ by their chosen function $A$ gives finitely many
families by Lemma~\ref{finite}. Each family shares $E_A$, which
has lower density at least $\rho_N$ and lies in $\sfD_N(b)$
by \eqref{commonE}. Hence $E_A$ determines $b$ and $\epsilon$.
At level two, \eqref{smalltests} gives both the asserted bounds on the number of families and the
specified discriminants. For $b=3,5,7$, taking $r=3b$,
$d=r+24j$ and $H=\Delta^j$ in \eqref{eq:space} gives a nonzero
space for every $j\ge0$. Thus each of these three classes occurs
in infinitely many weights.
\end{proof}

For instance, the unique normalized newform of weight four and
level six is
$f(z)=\eta(z)^2\eta(2z)^2\eta(3z)^2\eta(6z)^2$
\cite[Theorem~1.3]{CW}. It corresponds to $\eta(24z)^5$, whose
coefficient at $5$ is one. Thus
\[
 \liminf_{Y\to\infty}\frac1Y
 \#\{D\in\sfD_6(5):D<Y,\ L(f\otimes\chi_D,2)\ne0\}
          \ge\frac{9\kappa}{1024\pi^2}.
\]
At level two the weight-eight form $f(z)=\eta(z)^8\eta(2z)^8$
\cite[Theorem~1.2]{CW} corresponds to $\eta(8z)^9$. The latter series
begins with $q^3$, so $b_f=3$ and $\epsilon_f=-1$. Theorem~\ref{simul}
gives the twists by $-p$ for every prime $p\equiv3\bmod8$,
including $p=3$. Removing the primes from the common set of
Theorem~\ref{simul} leaves a set of composite $D$ of lower density
at least $\rho_2$, since the primes have density zero.

\appendix
\section{Hecke operators on cusp integrals}\label{period}

For both levels in Lemma~\ref{matrix} we use integrals from
infinity to the cusps as coordinates. A binomial sum gives the
contribution of the endpoints to the action of $T_p$. Periods
of weight-two forms show that the contribution from the choice
of paths cancels modulo eight.

\begin{proof}[Proof of Lemma~\ref{matrix}]
Conjugating $\Gamma_0(2N)$ by $\diag(2,1)$ gives
$\Gamma=\Gamma(2)\cap\Gamma_0(N/2)$. Modulo signs it is torsion
free and its compactified curve has genus zero. Indeed, levels
$4,12$ have indices $6,24$, respectively, with $3,6$ cusps and
no elliptic points \cite[Ch.~6]{Stein}. We may therefore
choose based loops around all but one cusp as free generators
of the fundamental group of the punctured sphere. Up to sign,
the corresponding elements of $\Gamma$ have the form
$\gamma_s=sT^ws^{-1}$ with $s\in\SL(\Z)$ and $Tz=z+1$.
For $s$ with first column $(a,c)^\tp$, the width $w$ is $2$
unless $N=6$ and $3\nmid c$, in which case it is $6$. In the
latter case replacing $s$ by a suitable $sT^m$ makes its lower
right entry divisible by three without changing $\gamma_s$.

Let $\mathcal P_j=\Z[X,Y]_j$ be the lattice of homogeneous polynomials
of degree $j$, with basis $X^{j-i}Y^i$ for $0\le i\le j$. Put
$\rho\left(\begin{smallmatrix}a&b\\c&d\end{smallmatrix}\right)P=P(aX+cY,bX+dY)$.
For $f\in S_{j+2}(\Gamma_0(2N))$ define
\[
 \Omega=\Omega_f=f(z/2)(zX+Y)^j\,dz,\qquad
 P(z)=\int_{i\infty}^z\Omega,\quad C_s=P(s\infty),\quad c(g)=P(g\infty).
\]
For $g\in\Gamma$, splitting the integral at $g\infty$ and
changing variables gives $P(gz)=c(g)+\rho(g)P(z)$. Evaluating
at $z=h\infty$ and at the fixed cusp of $\gamma_s$ gives
\begin{equation}\label{coc}
 c(gh)=c(g)+\rho(g)c(h),\qquad
 c(\gamma_s)=(I-\rho(\gamma_s))C_s .
\end{equation}

To prove injectivity, suppose all $C_s$ vanish. By \eqref{coc},
$c$ vanishes first on the generators and hence on all of $\Gamma$.
It follows that
\[
 E(z)=P(z)(1,-z)=\int_{i\infty}^z f(u/2)(u-z)^j\,du
\]
transforms in weight $-j$ for $\Gamma$. At any cusp, for
$s=\left(\begin{smallmatrix}a&b\\c&d\end{smallmatrix}\right)$,
$(E|_{-j}s)(z)=P(sz)(cz+d,-az-b)$ has at most polynomial growth
as the integral converges there. This growth excludes negative
Fourier powers at the cusp, so $E$ is holomorphic there. Since
its weight is negative, $E=0$. Differentiating $j+1$ times gives
$(-1)^j j!f(z/2)=0$. Thus the coefficients of the $C_s$ determine
$f$.

To compute the action of $T_p$ at the cusp $s\infty$, put
$h_p=(p-1)/2$ and use the symmetric representatives
\[
 \mathcal D(w)=\{\diag(p,1)\}\ \cup\
 \left\{\begin{pmatrix}1&wr\\0&p\end{pmatrix}:-h_p\le r\le h_p\right\}.
\]
For $A\in\mathcal D(2)$ we seek a factorization $As=g_A s B_A$
with $g_A\in\Gamma$ and $B_A\in\mathcal D(w)$. We choose $B_A$
with the same kernel as $As$ modulo $p$. This matches the two
sets bijectively, since $s$ is invertible and $p\nmid w$, so
both sets of kernels run through all lines once.
The image of $\adj(B_A)$ modulo $p$ is $\ker B_A$, so
$g_A=As\adj(B_A)s^{-1}/p$ is integral, of determinant one
and congruent to $I\bmod2$. For $N=6$, both $A$ and $sB_As^{-1}$
preserve the first coordinate line modulo three. For $sB_As^{-1}$ this follows
from upper triangularity if $3\mid c$. Otherwise $B_A$ is diagonal
modulo three and fixes the second coordinate line. Our choice of $s$
maps that line to the first, so $sB_As^{-1}$ fixes the first line.
Thus $g_A\in\Gamma$.

The Fourier formula for $T_p$ gives
$\Omega_{T_pf}=\sum_A\rho(\operatorname{adj} A)A^*\Omega_f$.
Indeed, the scalar factors are $p^{j+1}$ at $pz/2$ and $1/p$
at $(z/2+r)/p$. Since all representatives fix infinity, the
integral of $A^*\Omega_f$ from infinity to $s\infty$ is
$P(g_A s\infty)=c(g_A)+\rho(g_A)C_s$. Using
$\adj(A)g_A=s\adj(B_A)s^{-1}$ and the bijection $A\mapsto B_A$
gives
\begin{equation}\label{endpoint}
 C_s(T_pf)=\sum_A\rho(\operatorname{adj} A)c(g_A)
 +\rho(s)\left(\sum_{B\in\mathcal D(w)}\rho(\operatorname{adj} B)\right)\rho(s^{-1})C_s .
\end{equation}
We take congruences between operators in
$\operatorname{End}_{\Z}(\mathcal P_j)$, using the monomial basis above.
In the second term the inner sum is $(p+1)I\bmod8$.
Indeed, the coefficient of $X^{j-i}Y^i$ in its own image is
$p^i+p^{j-i+1}\equiv1+p\bmod8$, since $j$ is even and
$p^2\equiv1\bmod8$. In the binomial expansion, terms replacing
one $Y$ by $X$ cancel by symmetry. Two replacements introduce
the factor $w^2\sum_{r=-h_p}^{h_p}r^2$, divisible by eight
because $w$ is even and the nonzero $r$ occur in pairs.
All higher terms contain $w^3$.

Write each $g_A$ up to sign as a word in the generators. Expanding
the first term of \eqref{endpoint} by \eqref{coc} gives a sum
$\sum_{s'}K_{s,s'}C_{s'}$ with $K_{s,s'}\in\operatorname{End}_{\Z}(\mathcal P_j)$.
We must show that every entry of each block $K_{s,s'}$ is divisible
by eight. We first show that, across all the words for $g_A$, each
generator occurs as often as its inverse. To detect these signed
counts we use the weight-two forms
\[
 f_t(z)=E_2(z)-tE_2(tz),\qquad 1<t\mid 2N,
 \qquad E_2(z)=1-24\sum_{n\ge1}\sigma_1(n)q^n .
\]
The transformation law of $E_2$ \cite[Ch.~5]{Stein} shows that
$f_t$ is modular on $\Gamma_0(2N)$. Its Fourier expansion gives
$T_pf_t=(1+p)f_t$. The $f_t$ are linearly independent, as one
sees by comparing the coefficients at $1$ and then at the
divisors $t>1$ of $2N$ in increasing order.

Let $F_t$ be a primitive of $f_t(z/2)$. The invariance of
$f_t(z/2)\,dz$ under $\Gamma$ makes
$\ell_t(g)=F_t(gz)-F_t(z)$ independent of $z$ and hence a
homomorphism in $g$. Integrating the Fourier expansion at each
cusp gives $F_t(sz)=a_s z+b_s+o(1)$. If a linear combination
of the $\ell_t$ vanishes, the same combination of the $F_t$ is
invariant. Periodicity at each cusp forces its linear term to
vanish, so it is holomorphic on the compactified curve and
therefore constant. Differentiating and using independence of
the $f_t$ proves independence of the $\ell_t$. Their number
equals the number of generators, so the values of the $\ell_t$
on a word determine all its signed counts.

The eigenvalue identity for $f_t$ implies that
$\sum_A F_t(Az)-(p+1)F_t(z)$ has derivative zero.
The constant is zero by the expansion at infinity and the
symmetry $\sum_A Az=(p+1)z$. Replacing $z$ by $sz$ and using
$As=g_A s B_A$ now gives
$\sum_A\ell_t(g_A)=(p+1)F_t(sz)-\sum_B F_t(sBz)$.
As $z\to i\infty$, the right side tends to zero by the cusp
expansion and $\sum_B Bz=(p+1)z$. Thus $\sum_A\ell_t(g_A)=0$
for all $t$, proving that every total signed count is zero.

We now check that these counts control the first term of
\eqref{endpoint} modulo eight. By \eqref{coc}, each occurrence
of $\gamma=\gamma_{s'}$ or its inverse contributes a block
to the coefficient of $C_{s'}$ of the form
$\pm\rho(B)(I-\rho(\gamma))$, with $B\equiv I\bmod2$ and
$\det B=p$. Here $B$ is $\operatorname{adj} A$ times the preceding
part of the word, including the inverse letter itself for a
negative occurrence because
$c(\gamma^{-1})=-\rho(\gamma^{-1})c(\gamma)$.

Modulo eight we may replace $B$ by $B_0=\diag(1,p)$ in every
block. To see this, consider the operators
$\rho(B)-\rho(B_0)$ and $I-\rho(\gamma)$. Modulo four both
annihilate products of $X^2,Y^2$, since the matrices are
congruent to $I$ modulo two. Every other monomial of even degree
is such a product times $XY$. For
$B=(\begin{smallmatrix}a&b\\c&d\end{smallmatrix})$ we have
$\rho(B)XY=abX^2+(p+2bc)XY+cdY^2$, and the same formula holds
for $\gamma$ with $p$ replaced by $1$. Since $b,c$ are even,
both operators send every monomial into twice the span of
products of squares modulo four. In their composition the
first operator kills twice this span modulo eight and also
kills four times the full lattice, since it is even. Hence
\[
          (\rho(B)-\rho(B_0))(I-\rho(\gamma))\equiv0\pmod8.
\]
For each generator the positive and negative occurrences now
contribute opposite blocks modulo eight. Their counts agree, so
only the second term of \eqref{endpoint} remains modulo eight.
Since all the blocks have integral entries, the action on our
coordinates has the required form $(1+p)I+8M_p$.
\end{proof}

\section{A trace calculation at primes}\label{trace}
We prove Lemma~\ref{prime} by adapting the weight-two calculation
of Burungale and Tian \cite[\S7.4.3]{BT}. The newform expansion
may introduce denominators, so we reduce modulo two only after
summing the traces.

\begin{proof}[Proof of Lemma~\ref{prime}]
By the newform decomposition \cite{LiNew}, $H$ is a linear
combination of normalized newforms $f_i$ of levels $M_i\mid M$
and their dilations by divisors of $M/M_i$. Only the undilated
forms contribute at $q$ and $qq'$, since the fresh primes are
coprime to $M$. The same holds at $pq$ and $p^m$ under the
additional hypotheses on $p$. Indeed, the conductor of $\chi$
divides $M_i$ and is divisible by $p$, while $p\parallel M$,
so $p\nmid M/M_i$.

Write $a_i(n)=f_i[n]$ and let $c_i$ be the coefficient of the
undilated $f_i$. Comparing finitely many Fourier coefficients
determines the expansion uniquely. Since the $a_i(n)$ are
algebraic and $H$ has integral coefficients, the $c_i$ are
algebraic as well.

Let $G$ be the Galois group of the maximal extension of $\Q$
unramified outside the primes of $NV_0$ and infinity. In a
common finite extension $K/\Q_2$ containing the $c_i$, take the
two-dimensional Galois representations $\rho_i$ of the $f_i$,
with traces $t_i$ and common determinant
$\varepsilon=\chi\chi_{\rm cyc}^{w-1}$, where $\chi_{\rm cyc}$
is the $2$-adic cyclotomic character. Here $2\mid N$.
We use Deligne's theorem \cite{Deligne} and local compatibility
\cite[Th\'eor\`eme (A)]{Carayol} in the form stated by Hida
\cite[Theorems~3.1 and~3.3(2)(a)]{Hida}.
Thus $t_i(\mathrm{Frob}_q)=a_i(q)$ at arithmetic Frobenius
and $\varepsilon(y)\in\Z_2^\times$.

Chebotarev's theorem \cite[\S2.1]{SerreCheb} and continuity
extend the integrality of $H[q]$ and the evenness of $H[qq']$
to the following statements for all $y,z\in G$.
\[
 \mathcal T(y)=\sum_i c_i t_i(y)\in\Z_2,\qquad
 \sum_i c_i t_i(y)t_i(z)\in2\Z_2 .
\]
Indeed, in every finite quotient we may prescribe the conjugacy
classes of $y$ and $z$ independently as Frobenius classes at
distinct fresh primes $q,q'$. By multiplicativity, the displayed
sums are therefore limits of $H[q]$ and $H[qq']$, respectively.
This use of the full sums requires no integrality of the $c_i$.

For $2\times2$ matrices the identity
$\tr(AB)\tr B=\tr(AB^2)+\det(B)\tr A$
applied to $A=\rho_i(y)$ and $B=\rho_i(z)$ gives, after summing,
$\sum_i c_i t_i(yz)t_i(z)=\mathcal T(yz^2)+\varepsilon(z)\mathcal T(y)$.
The left side is even and $\varepsilon(z)\equiv1\bmod2$, giving
$\mathcal T(yz^2)\equiv\mathcal T(y)\pmod2$.

By continuity $\mathcal T\bmod2$ factors through the quotient by
the closed subgroup generated by squares. This quotient is
elementary abelian,
so its continuous quadratic characters separate points, as is seen
in finite quotients. By the classification of quadratic fields
these characters are generated by the signs on $\sqrt{-1}$ and
$\sqrt a$ for primes $a\mid NV_0$. Thus $\mathcal T\bmod2$
depends only on the corresponding sign bits. At $\mathrm{Frob}_q$
they form precisely $\ell_{V_0}(q)$, giving the required function $f$.
Complex conjugation changes the sign of $\sqrt{-1}$ alone and
has trace zero in every $\rho_i$, so $f(1,0,\ldots,0)=0$.

To isolate the bit at $p$, choose an inertia element $\tau$ at $p$
that negates $\sqrt p$, and let $\phi$ be a lift of arithmetic
Frobenius at $p$. In suitable bases local compatibility gives
\[
 \rho_i(\tau)=\diag(1,-1),\qquad
 \rho_i(\phi)=\diag(\beta_i,\varepsilon(\phi)/\beta_i),\qquad \beta_i=a_i(p).
\]
Indeed the level and conductor exponents at $p$ are both one.
The unramified line has arithmetic Frobenius eigenvalue $a_i(p)$
by local compatibility. Inertia on the other line acts by the
Legendre character at $p$. The two distinct inertia eigenspaces
are stable under Frobenius, since this quadratic character is
invariant under conjugation by the decomposition group. Since $p$
is odd, inertia fixes $\sqrt{-1}$, so it acts on the square roots
of $(-1)^{(p-1)/2}p$ and $p$ in the same way.

The trace difference $t_i(y)-t_i(y\tau)$ is twice the lower
right entry of $\rho_i(y)$. Multiplication by $\rho_i(\phi)$
scales this entry by $\varepsilon(\phi)/\beta_i$, so
\[
 \varepsilon(\phi)(t_i(y)-t_i(y\tau))
       =\beta_i(t_i(y\phi)-t_i(y\tau\phi)).
\]
We sum this identity with weights $c_i$. By the same Frobenius
approximation, $\sum_i c_i\beta_i t_i(y)$ is a limit of $H[pq]$
and hence reduces to $g$ on the sign bits of $y$ under the
hypothesis of \eqref{flip}. Multiplication by $\tau$ toggles only
the $p$-bit. Thus if the other bits of $y$ are $x$, the left
side reduces to $f(x,0)+f(x,1)$, since $\varepsilon(\phi)$ is odd.
Multiplication by $\phi$ adds $t=\ell_{V_0/p}(p)$ to the other bits
and at most interchanges the two $p$-bits. The right side
therefore reduces to $g(x+t,0)+g(x+t,1)$, proving \eqref{flip}.

Finally $U_pf_i=\beta_i f_i$ gives $a_i(p^m)=\beta_i^m$.
Each $\beta_i$ is a unit in $\mathcal O_K$ since the unramified
character has compact image. Hence $\beta_i^{2m!-1}\to\beta_i^{-1}$
by finiteness of $(\mathcal O_K/2^a\mathcal O_K)^\times$ for each $a$.
If all odd powers give even coefficients, then
\[
 \sum_i c_i\beta_i=H[p]\in2\Z_2,\qquad
 \sum_i c_i/\beta_i=\lim_m H[p^{2m!-1}]\in2\Z_2 .
\]
Adding or subtracting $\varepsilon(\phi)$ times the second sum
from the first gives $\mathcal T(\phi)$ and $\mathcal T(\tau\phi)$,
respectively. Both are even, and the corresponding sign lists
are $(t,0)$ and $(t,1)$ in some order. Hence $f(t,0)=f(t,1)=0$.
\end{proof}

\subsection*{Declaration of AI use}
ChatGPT and Codex were used to assist in developing the proofs and preparing the manuscript. This version is preliminary, and we plan to refine the exposition in a future revision to make the arguments easier to follow.

\end{document}